\makeatletter
\def\input@path{{siamart_251216/}}
\makeatother
\documentclass[final]{siamart251216}
\usepackage{amssymb,booktabs,microtype,needspace}
\newsiamremark{remark}{Remark}
\newsiamremark{example}{Example}

\newcommand{\dist}{\operatorname{dist}}
\title{Joint Error Bounds and Quadratic Growth in Nonlinear Semidefinite Programming}
\author{Xinyi Zheng\thanks{School of Mathematical Sciences, University of Chinese Academy of Sciences, Beijing, P.R. China. Institute of Applied Mathematics, Academy of Mathematics and Systems Science, Chinese Academy of Sciences, Beijing, P.R. China (\email{zhengxinyi@mails.ucas.ac.cn}).}
\and Chao Ding\thanks{Institute of Applied Mathematics, Academy of Mathematics and Systems Science, Chinese Academy of Sciences, Beijing, P.R. China. School of Mathematical Sciences, University of Chinese Academy of Sciences, Beijing, P.R. China (\email{dingchao@amss.ac.cn}).}}
\makeatletter
\ifx\@author\@empty\author{\mbox{}}\fi
\makeatother
\headers{Joint Error Bounds and Quadratic Growth}{X. Zheng and C. Ding}
\begin{document}
\maketitle

\begin{abstract}
In this paper, we study a joint error bound for the equality and
complementarity conditions in nonlinear semidefinite programming
and its implications for multiplier stability and quadratic growth.
We first use the Schur complement to characterize the joint error
bound in terms of primal error bounds on faces of the reduced
semidefinite cone. These estimates must hold uniformly over all
nearby negative semidefinite multiplier blocks. Based on this characterization, we show that at
a tilt-stable local minimizer the joint error bound is equivalent
to the Aubin property of the optimal primal--dual solution mapping
under linear perturbations of the objective function.
For the study of quadratic growth, it suffices to consider the face
exposed by a Lagrange multiplier block of maximum rank. Under the
corresponding error bound, we derive exact formulas for the second
subderivative and the quadratic growth modulus in terms of any
Lagrange multiplier, even in the absence of primal metric subregularity.
Finally, we show that at a local minimizer satisfying the joint error
bound, quadratic growth, the second-order sufficient condition,
noncriticality and semi-isolated calmness of the canonically perturbed
Karush--Kuhn--Tucker system are equivalent for any multiplier.
\end{abstract}

\section{Introduction}
Consider the following nonlinear semidefinite programming (NLSDP) problem
\begin{equation}\label{eq:NLSDP}
 \min_{x\in\mathcal X} f(x)\qquad
 \text{subject to }\ h(x)=0,\quad G(x)\in K ,
\end{equation}
where $\mathcal X$ is a finite-dimensional Euclidean space,
$K=\mathbb S^n_+$ is the positive semidefinite cone, and
$f:\mathcal X\to\mathbb R$, $h:\mathcal X\to\mathbb R^e$ and
$G:\mathcal X\to\mathbb S^n$ are $C^2$ near the reference point.
We allow $e=0$. On the real symmetric matrices $\mathbb S^n$ we
use the trace inner product and the Frobenius norm.
Let $\mathcal F$ be the feasible set of \eqref{eq:NLSDP} and
$L(x,y,\Gamma)=f(x)+\langle y,h(x)\rangle+\langle\Gamma,G(x)\rangle$
its Lagrangian function. For each integer $m\ge1$, let
\begin{equation}\label{SDPcomplementarityset}
 \Omega^m=\{(X,\Gamma)\in\mathbb S^m\times\mathbb S^m:
                 X\succeq0,\ \Gamma\preceq0,\ X\Gamma=0\}.
\end{equation}
Thus $\Omega^n$ is the graph of the normal cone mapping $N_K$.
The Karush--Kuhn--Tucker (KKT) system of \eqref{eq:NLSDP} consists
of $\nabla_xL(x,y,\Gamma)=0$ and $(x,\Gamma)\in\mathcal F_{\rm g}$, where
\[
 \mathcal F_{\rm g}=\{(x,\Gamma):h(x)=0,\ (G(x),\Gamma)\in\Omega^n\}.
\]
Let $\mathcal M(\bar x)$ denote the set of Lagrange multipliers
$(y,\Gamma)$ at $\bar x$. For any $(\bar x,\overline{\Gamma})\in\mathcal F_{\rm g}$,
we study the \emph{joint error bound}
\begin{equation}\label{ob:EB}
 \dist((x,\Gamma),\mathcal F_{\rm g})
 \le\kappa\big(\|h(x)\|+\dist((G(x),\Gamma),\Omega^n)\big)
\end{equation}
for some $\kappa>0$ and all nearby $(x,\Gamma)$, without requiring stationarity.

Our interest in \eqref{ob:EB} stems from the study of quadratic
growth. The growth modulus at $\bar x\in\mathcal F$ is the supremum
of all $\mu$ such that $f(x)\ge f(\bar x)+\mu\|x-\bar x\|^2/2$ for
all nearby $x\in\mathcal F$. Quadratic growth holds if this modulus
is positive. When $\bar x$ admits several multipliers, under what
conditions does each give the exact modulus?

For each $i=0,1$, consider minimizing $f$ over $\{x\in\mathbb R^2:G_i(x)\succeq0\}$, where
\begin{equation}\label{eq:two}
 f(x)=x_1+\tfrac12\|x\|^2,\quad
 G_0(x)=x_1 I_2,\quad G_1(x)=\operatorname{diag}(x_1,x_1+x_2^2).
\end{equation}
Both problems have the same feasible set $x_1\ge0$, constraint
derivative at zero and multiplier set $\{\Gamma\preceq0:\operatorname{tr}\Gamma=-1\}$.
Since $f(x)\ge\|x\|^2/2$ for $x_1\ge0$ with equality at $x_t=(0,t)$,
the growth modulus is one. Along the unit critical directions
$(0,\pm1)$ the Lagrangian Hessian gives one for $G_0$ and
$1+2\Gamma_{22}$ for $G_1$. Thus every multiplier gives the exact
modulus for $G_0$, whereas only $-\operatorname{diag}(1,0)$ does so for $G_1$.

These are precisely the multipliers that remain valid at the
unique minimizer $x_t$ when $f(x)$ is replaced by $f(x)-tx_2$,
$t\ne0$. Indeed, stationarity in $x_1$ still gives
$\operatorname{tr}\Gamma=-1$, while $G_0(x_t)=0$ and
$G_1(x_t)=\operatorname{diag}(0,t^2)$. For $G_1$, complementarity
forces $\Gamma_{22}=0$, so the unique multiplier is at distance
$1/\sqrt2$ from $\overline{\Gamma}=-I_2/2$. The residual in
\eqref{ob:EB} at $(x_t,\overline{\Gamma})$ is at most $t^2$. Yet every
matrix near $\overline{\Gamma}$ is negative definite, so complementarity
requires $G_1(x)=0$ and hence $x=0$, at distance $|t|$.
Thus \eqref{ob:EB} fails for $G_1$ but holds for $G_0$
(Example~\ref{ex:kkt-split-background}).

The bound \eqref{ob:EB} amounts to the calmness of the perturbed
feasible set mapping studied by Ding, Sun and Ye
\cite[(9) and Section~6]{DSYe14}. For general complementarity systems,
Fischer, Izmailov and Jelitte \cite[Theorem~5.1]{FIJ25} gave equivalent
formulations via metric subregularity and subtransversality.
The sufficient conditions based on limiting normals in
\cite[Proposition~2.3(i)]{DSYe14} and \cite[Proposition~5.3]{FIJ25}
can fail even when \eqref{ob:EB} holds (Example~\ref{ex:kkt-split-background}).

To characterize \eqref{ob:EB}, let $\overline{P}_{\bar\alpha}$ have $k$
orthonormal columns spanning $\ker G(\bar x)$ and let $g(x)$ be the
Schur complement of the positive definite block of $G(x)$ on
$\operatorname{ran}G(\bar x)$. We show that \eqref{ob:EB} is equivalent
to a local error bound for
\[
 h(x)=0,\qquad g(x)\in\{Y\in\mathbb S^k_+:YW=0\},
\]
with a common constant and neighborhood for all $W\preceq0$ near
$\overline{P}_{\bar\alpha}^\top\overline{\Gamma}\,\overline{P}_{\bar\alpha}$.
No stationarity condition is imposed on $W$. We can thus correct
$x$ keeping $W$ fixed, although the full matrix multiplier may vary.
In \eqref{eq:two} all blocks near $-I_2/2$ expose the zero face.
The resulting system $G_i(x)=0$ defines a line for $G_0$ and
reduces to the origin for $G_1$.

In general, the zero face gives the system $h(x)=0$, $g(x)=0$,
which locally describes the feasible points preserving the rank
of $G(\bar x)$. To account for possible rank increases, consider
a nonzero $R=g'(\bar x)d=\overline{P}_{\bar\alpha}^\top(G'(\bar x)d)
\overline{P}_{\bar\alpha}\succeq0$ complementary to the reference
block, with $h'(\bar x)d=0$. The eigenvalues of $R$ give the first-order
changes in the zero eigenvalues of $G(\bar x)$ along $d$.
If $h=0$ admits a local error bound, \eqref{ob:EB} holds if and only
if the system $h=0$, $g=0$ admits a local error bound and
\[
 g'(\bar x)(\ker h'(\bar x))+R\mathbb S^kR=\mathbb S^k
\]
for every such $R$ (Theorem~\ref{ob:character}). Here $R\mathbb S^kR$
consists of symmetric matrices with range in $\operatorname{ran}R$.
We derive this spanning condition by considering small rotations of
$\operatorname{ran}R$.

To see the role of the spanning condition, fix a KKT triple
$(\bar x,\bar y,\overline{\Gamma})$. The directions $d$ above are
critical since stationarity gives $f'(\bar x)d=0$. Consider small
tilts $f(x)-\langle a,x\rangle$ keeping $\bar x$ stationary. We show
that the condition holds for all such $R$ if and only if each
nearby multiplier for one such tilt $a$ has a counterpart for any
other such tilt $a'$ within $c\|a-a'\|$ for a common $c$
(Proposition~\ref{prop:relative}).

In \eqref{eq:two} both minimizers are tilt-stable, i.e., the minimizer
in a fixed ball is unique and Lipschitz continuous in $a$ near zero.
If $\bar x$ is tilt-stable, the same multiplier estimate at the
respective minimizers for all small tilts is equivalent to \eqref{ob:EB}.
For any fixed KKT triple, \eqref{ob:EB} characterizes the Aubin property
of the KKT solution mapping under tilts after adding a sufficiently large
multiple of $\|x-\bar x\|^2$ to the objective (Theorem~\ref{thm:tilt}).

We now return to quadratic growth for the original problem.
Let $\varphi$ equal $f$ on $\mathcal F$ and $+\infty$ elsewhere.
Under the primal metric
subregularity constraint qualification (MSCQ), i.e.,
$\dist(x,\mathcal F)\le c(\|h(x)\|+\dist(G(x),K))$ locally,
Mohammadi, Mordukhovich and Sarabi \cite[Theorems~5.6 and~6.2]{MMS}
obtained the second subderivative $d^2\varphi(\bar x\mid0)$ by maximizing
the sum of the Lagrangian Hessian and cone curvature terms over
$\mathcal M(\bar x)$ in each critical direction. In nonlinear programming,
Andreani et al.~\cite{ABHS17} used a multiplier of maximal positive
support to obtain second-order necessity for all multipliers.
For conic programs, Andreani et al.~\cite[Theorem~2 and Proposition~3]{AHMR}
proved such a condition and multiplier independence of the form on
the critical cone under the strong constant rank of the subspace
component condition (Strong-CRSC).

Under MSCQ, multiplier independence makes every multiplier a maximizer.
Without MSCQ the common value may differ from the second subderivative.
Replace $G_1$ in \eqref{eq:two} by $G_2(x)=\operatorname{diag}(x_1^3,x_1+x_2^2)$.
The feasible set is unchanged, but at $(-t,\sqrt t)$, $t>0$, the
distance to $\mathcal F$ is $t$ and the cone residual is $t^3$. Stationarity
forces $\Gamma_{22}=-1$, so the form along $(0,v)$ equals
$(1+2\Gamma_{22})v^2=-v^2$ for all multipliers. Yet
$d^2\varphi(0\mid0)(0,v)=v^2$ by equality in the growth bound along $(0,tv)$.

Our approach is to attain the second-order lower bounds for all
multipliers simultaneously. Choose $W_*$ of maximum rank among
the blocks $W=\overline{P}_{\bar\alpha}^\top\Gamma\overline{P}_{\bar\alpha}$
of $(y,\Gamma)\in\mathcal M(\bar x)$. By convexity of $\mathcal M(\bar x)$,
$\ker W_*\subseteq\ker W$ for each such $W$. Thus the error bound
for $W_*$ alone yields, for each critical direction $d$, feasible
$x_t=\bar x+td+O(t^2)$ with $g(x_t)W=0$ for all KKT blocks $W$.
All reduced Lagrangians agree with $f$ at these points. Hence each
multiplier gives the second subderivative on the critical cone and,
by minimization over unit critical directions, the exact growth
modulus (Theorem~\ref{thm:d2}). Neither MSCQ nor Strong-CRSC is
necessary or sufficient for \eqref{ob:EB} (Example~\ref{ex:crsc}).

To relate growth to stability, consider the canonically perturbed KKT mapping
\begin{equation}\label{eq:KKT-NLSDP-p}
 S(\delta)=\{(x,y,\Gamma):\nabla_xL(x,y,\Gamma)=a_1,\
 h(x)=a_2,\ (G(x)-b,\Gamma)\in\Omega^n\},
\end{equation}
where $\delta=(a_1,a_2,b)\in\mathcal X\times\mathbb R^e\times\mathbb S^n$.
Semi-isolated calmness of $S$ at $0$ for $(\bar x,\bar y,\overline{\Gamma})\in S(0)$
means that for some $c>0$,
\begin{equation}\label{eq:calm-KKT2}
 \|x-\bar x\|+\dist((y,\Gamma),\mathcal M(\bar x))\le c\|\delta\|
\end{equation}
for all small $\delta$ and nearby $(x,y,\Gamma)\in S(\delta)$.
Example~\ref{ex:ob-failure} violates \eqref{eq:calm-KKT2} despite
quadratic growth and uniform face estimates over all KKT blocks.
Mordukhovich and Sarabi \cite[Theorem~5.6]{MSarabiV4} proved that
\eqref{eq:calm-KKT2} implies noncriticality and obtained the converse
under multiplier calmness and a closedness condition. We verify both
if no nonzero $R$ exists or if the spanning condition holds for
some such $R$ (Remark~\ref{rem:bridge} and Corollary~\ref{split:semi-all}).
Under \eqref{ob:EB} at one KKT multiplier, noncriticality and
\eqref{eq:calm-KKT2} hold at all multipliers or at none. At a local
minimizer they are equivalent to quadratic growth and to the second-order
sufficient condition (SOSC) at any multiplier (Theorem~\ref{thm:growth}).

After the preliminaries in Section~\ref{sec:prelim}, we characterize
\eqref{ob:EB} in Section~\ref{sec:geometry-obstruction} and study its implications
for multiplier stability and quadratic growth in Sections~\ref{sec:kkt-split}
and~\ref{sec:growth}, respectively. We present examples in
Section~\ref{sec:examples} and conclude in Section~\ref{sec:conclusion}.

\section{Preliminaries}\label{sec:prelim}
We use Euclidean product norms and denote the closed unit ball by
$\mathbb B$. We write $E_{ii}=e_ie_i^\top$ for the diagonal matrix
units, omit empty blocks and let $\Omega^0$ consist of the empty pair.
For a nonempty closed convex set $D$, let $\Pi_D$ denote the metric
projection onto $D$.

In \eqref{ob:EB} we may replace $\dist((G(x),\Gamma),\Omega^n)$ by
$\|G(x)-\Pi_K(G(x)+\Gamma)\|_F$. Indeed, for $Z=\Pi_K(X+\Gamma)$,
the Lipschitz mapping $(X,\Gamma)\mapsto X-Z$ vanishes on $\Omega^n$,
while $(Z,X+\Gamma-Z)\in\Omega^n$ lies at distance $\sqrt2\|X-Z\|_F$
from $(X,\Gamma)$.

For a closed set $D$ and $z\in D$, $d\in T_D(z)$ if $z+t_id_i\in D$
for some $t_i\downarrow0$ and $d_i\to d$. The inner tangent cone
$T_D^i(z)$ requires this approximation for every prescribed $t_i\downarrow0$.
The polar $T_D(z)^\circ=\{v:\langle v,d\rangle\le0\ \forall d\in T_D(z)\}$
is the regular normal cone. Limits of regular normals at points of
$D$ tending to $z$ form the limiting normal cone $N_D(z)$.
For convex $D$ the two normal cones coincide.

For $(X,Y)\in\Omega^n$, let $X+Y=P\Lambda P^\top$ be an orthogonal
eigenvalue decomposition with eigenvalues in nonincreasing order.
Partition $P=[P_\alpha\ P_\beta\ P_\gamma]$ according to the positive,
zero and negative eigenvalues, counting multiplicities. Since
$X=\Pi_K(X+Y)$ and $Y=\Pi_{-K}(X+Y)$,
\[
 P^\top XP=\begin{bmatrix}\Lambda_{\alpha\alpha}&0&0\\0&0&0\\0&0&0\end{bmatrix},
 \qquad
 P^\top YP=\begin{bmatrix}0&0&0\\0&0&0\\0&0&\Lambda_{\gamma\gamma}\end{bmatrix}.
\]
Thus $\operatorname{ran}P_\alpha=\operatorname{ran}X$,
$\operatorname{ran}P_\beta=\ker X\cap\ker Y$ and
$\operatorname{ran}P_\gamma=\operatorname{ran}Y$.
For $\widetilde H=P^\top HP$ we write
$\widetilde H_{\beta\gamma}=P_\beta^\top HP_\gamma$ and similarly for
the other blocks. The following result can be derived from
\cite[(14)]{DSYe14} and \cite[Theorem~4.7]{SSun02}. We give a direct proof.

\begin{proposition}\label{prop:T_Omega-formula}
Let $(X,Y)\in\Omega^n$ and let $P_\beta$ be as above.
Then $T^i_{\Omega^n}(X,Y)=T_{\Omega^n}(X,Y)$ and, for any
$U,V\in\mathbb S^n$,
\begin{equation}\label{eq:T_Omega}
 (U,V)\in T_{\Omega^n}(X,Y)
 \iff XV+UY=0,\quad
 (P_\beta^\top UP_\beta,P_\beta^\top VP_\beta)\in\Omega^{|\beta|}.
\end{equation}
\end{proposition}
\begin{proof}
Suppose $(U,V)\in T_{\Omega^n}(X,Y)$ and choose $t_i\downarrow0$
and $(U_i,V_i)\to(U,V)$ with $(X+t_iU_i,Y+t_iV_i)\in\Omega^n$.
Expanding the product gives $XV+UY=0$, while compression to the
common kernel gives $\widetilde U_{\beta\beta}\succeq0$ and
$\widetilde V_{\beta\beta}\preceq0$. Since $P_\beta^\top X=0$ and
$YP_\beta=0$, the $\beta\beta$ block of the exact product is
$t_i^2P_\beta^\top U_iV_iP_\beta=0$. Dividing by $t_i^2$ and taking
limits gives $0=(\widetilde U\widetilde V)_{\beta\beta}=
\widetilde U_{\beta\beta}\widetilde V_{\beta\beta}$, since $XV+UY=0$
implies $\widetilde V_{\alpha\beta}=0$ and $\widetilde U_{\beta\gamma}=0$.

Conversely, assume the right-hand side of \eqref{eq:T_Omega}.
To construct a curve in $\Omega^n$ with derivative $(U,V)$ at zero,
let $S$ be skew-symmetric with zero diagonal blocks and
\[
 S_{\alpha\beta}=-\Lambda_{\alpha\alpha}^{-1}\widetilde U_{\alpha\beta},
 \quad S_{\alpha\gamma}=-\Lambda_{\alpha\alpha}^{-1}\widetilde U_{\alpha\gamma},
 \quad S_{\beta\gamma}=\widetilde V_{\beta\gamma}\Lambda_{\gamma\gamma}^{-1}.
\]
Since $XV+UY=0$ gives $S_{\alpha\gamma}\Lambda_{\gamma\gamma}
=\widetilde V_{\alpha\gamma}$, we can use the same rotation
$P(t)=P\exp(tS)$ in both matrices. Set
\[
 \begin{aligned}
 X(t)&=P(t)\operatorname{diag}(\Lambda_{\alpha\alpha}
             +t\widetilde U_{\alpha\alpha},t\widetilde U_{\beta\beta},0)P(t)^\top,\\
 Y(t)&=P(t)\operatorname{diag}(0,t\widetilde V_{\beta\beta},
             \Lambda_{\gamma\gamma}+t\widetilde V_{\gamma\gamma})P(t)^\top .
 \end{aligned}
\]
For small $t>0$ the outer blocks retain their signs and the middle
blocks are complementary, so $(X(t),Y(t))\in\Omega^n$. Since $XV+UY=0$
also gives $\widetilde V_{\alpha\alpha}=0$ and $\widetilde U_{\gamma\gamma}=0$,
we have $X'(0)=U$ and $Y'(0)=V$. Evaluating the curve along any
$t_i\downarrow0$ gives $(U,V)\in T^i_{\Omega^n}(X,Y)$.
\end{proof}

Fix $(\bar x,\overline{\Gamma})\in\mathcal F_{\rm g}$ and apply the
above spectral decomposition to $G(\bar x)+\overline{\Gamma}$. Put
$\bar\alpha=\beta\cup\gamma$ and $k=|\bar\alpha|=\dim\ker G(\bar x)$.
To compare different multipliers we fix an orthogonal eigenbasis
$\overline{P}=[\overline{P}_\alpha\ \overline{P}_{\bar\alpha}]$ of
$G(\bar x)$ and write, for $M\in\mathbb S^n$,
\[
 \overline{P}^\top G(\bar x)\overline{P}
 =\begin{bmatrix}\Lambda_{\alpha\alpha}&0\\0&0\end{bmatrix},
 \qquad
 \widehat M=\overline{P}^\top M\overline{P}
 =\begin{bmatrix}
 \widehat M_{\alpha\alpha}&\widehat M_{\alpha\bar\alpha}\\
 \widehat M_{\bar\alpha\alpha}&\widehat M_{\bar\alpha\bar\alpha}
 \end{bmatrix}.
\]
Although $P_{\bar\alpha}$ and $\overline{P}_{\bar\alpha}$ span the
same kernel, only the latter is fixed. For $M$ near $G(\bar x)$,
$\widehat M_{\alpha\alpha}\succ0$. Define
\begin{equation}\label{ob:schur}
 \begin{aligned}
 q(M)&=\widehat M_{\bar\alpha\bar\alpha}
       -\widehat M_{\bar\alpha\alpha}\widehat M_{\alpha\alpha}^{-1}
        \widehat M_{\alpha\bar\alpha},\\
 g(x)&=q(G(x)),\qquad
 \mathcal Z=\{x:h(x)=0,\ g(x)=0\}.
 \end{aligned}
\end{equation}
If $G(\bar x)$ is diagonal with nonincreasing entries, we take
$\overline{P}=I_n$. Thus $q(M)=M$ if $G(\bar x)=0$. For $k=0$
the Schur complement is empty. Since the off-diagonal blocks vanish
at $G(\bar x)$, we have
$g'(\bar x)d=\overline{P}_{\bar\alpha}^\top(G'(\bar x)d)\overline{P}_{\bar\alpha}$.

To reduce the complementarity conditions, let $W\in\mathbb S^k$ and put
\[
 T(M)=\overline{P}
 \begin{bmatrix}I&0\\
 \widehat M_{\bar\alpha\alpha}\widehat M_{\alpha\alpha}^{-1}&I
 \end{bmatrix},\qquad
 \Psi(M,W)=T(M)^{-\top}\begin{bmatrix}0&0\\0&W\end{bmatrix}T(M)^{-1}.
\]
The factorization $M=T(M)\operatorname{diag}(\widehat M_{\alpha\alpha},q(M))T(M)^\top$
gives, for all $x$ near $\bar x$,
\[
 G(x)\succeq0\iff g(x)\succeq0,\qquad
 \operatorname{rank}G(x)=|\alpha|+\operatorname{rank}g(x).
\]
Thus $\mathcal Z$ consists locally of the feasible points preserving
the rank of $G(\bar x)$. For $\Gamma\in\mathbb S^n$ and
$W=\overline{P}_{\bar\alpha}^\top\Gamma\overline{P}_{\bar\alpha}$ we have
\begin{equation}\label{ob:lift}
 (M,\Gamma)\in\Omega^n
 \ \Longleftrightarrow\
 (q(M),W)\in\Omega^k,\quad \Gamma=\Psi(M,W).
\end{equation}
Indeed, the last $k$ columns of $T(M)$ are $\overline{P}_{\bar\alpha}$,
so the trailing block of $T(M)^\top\Gamma T(M)$ is $W$. Since
$\widehat M_{\alpha\alpha}\succ0$, $M\Gamma=0$ holds if and only if the
first block row and column of $T(M)^\top\Gamma T(M)$ vanish and
$q(M)W=0$. The signs follow by congruence. By \eqref{ob:schur},
$q'(M)H$ is the trailing block of $T(M)^{-1}HT(M)^{-\top}$, so
$q'(M)^*W=\Psi(M,W)$. For $D\in\mathbb S^k$, adding
$\overline{P}_{\bar\alpha}D\overline{P}_{\bar\alpha}^\top$ to $M$
adds $D$ to $q(M)$ without changing $T(M)$ or $\Psi(M,W)$.

Write $\mathbb S^k_-=-\mathbb S^k_+$ and denote the negative
definite cone by $\mathbb S^k_{--}$. Each $W\in\mathbb S^k_-$
exposes the face $\Pi_{\ker W}\mathbb S^k_+\Pi_{\ker W}
=\{Q\succeq0:QW=0\}$. Define
\[
 \mathcal F_W=\{x:h(x)=0,\ g(x)\in \Pi_{\ker W}\mathbb S^k_+\Pi_{\ker W}\}.
\]
For $x$ near $\bar x$, \eqref{ob:lift} gives $x\in\mathcal F_W$ if and
only if $(x,\Psi(G(x),W))\in\mathcal F_{\rm g}$. Thus the full matrix
multiplier may vary with $x$ even when $W$ is fixed.

Since $\operatorname{ran}P_\beta=\ker G(\bar x)\cap\ker\overline{\Gamma}$,
the columns of $\overline{P}_{\bar\alpha}^\top P_\beta$ form an
orthonormal basis of the kernel of
$\overline{P}_{\bar\alpha}^\top\overline{\Gamma}\,\overline{P}_{\bar\alpha}$.
The first-order changes of $g$ in this face along directions in
$\ker h'(\bar x)$ form the cone
\begin{equation}\label{ob:R}
 \begin{aligned}
 \mathcal R
 &=\{g'(\bar x)d:h'(\bar x)d=0,\ g'(\bar x)d\succeq0,\
       (g'(\bar x)d)\overline{P}_{\bar\alpha}^\top\overline{\Gamma}\,\overline{P}_{\bar\alpha}=0\}\\
 &=g'(\bar x)(\ker h'(\bar x))\cap
     \overline{P}_{\bar\alpha}^\top P_\beta\mathbb S^{|\beta|}_+
                      P_\beta^\top\overline{P}_{\bar\alpha}.
 \end{aligned}
\end{equation}

\section{A characterization of the joint error bound}\label{sec:geometry-obstruction}
The bound \eqref{ob:EB} allows both $x$ and $\Gamma$ to vary. We
show that it is equivalent to an error bound for $\mathcal F_W$
uniform over all nearby blocks $W\preceq0$.

\subsection{Necessary and sufficient conditions}\label{sec:geometric-iff}
If $W\prec0$, then $\mathcal F_W=\mathcal Z$. For singular $W$,
the rank of $G(x)$ may increase on $\mathcal F_W$. For $0\ne R\in\mathcal R$
of rank $r$, we have $R\mathbb S^kR=\Pi_{\operatorname{ran}R}\mathbb S^k
\Pi_{\operatorname{ran}R}$. Indeed, in a basis with
$R=\operatorname{diag}(R_1,0)$ and $R_1\succ0$, the leading block
of $RZR$ ranges over $\mathbb S^r$ as $Z$ varies in $\mathbb S^k$.

\begin{theorem}[Characterization of the joint error bound]\label{ob:character}
Let $(\bar x,\overline{\Gamma})\in\mathcal F_{\rm g}$. The joint error
bound \eqref{ob:EB} holds if and only if the following three conditions hold.
\begin{itemize}
\item[(i)] For some $C>0$, the system $h(x)=0$, $g(x)=0$ satisfies
\begin{equation}\label{ob:zero}
 \dist(x,\mathcal Z)\le C\big(\|h(x)\|+\|g(x)\|_F\big)
 \qquad (x\ \text{near }\bar x).
\end{equation}
\item[(ii)] For every nonzero $R$ in the cone $\mathcal R$ of \eqref{ob:R},
\begin{equation}\label{ob:rank}
 g'(\bar x)(\ker h'(\bar x))+R\mathbb S^kR=\mathbb S^k .
\end{equation}
\item[(iii)] For all $(x,W)$ near $(\bar x,\overline{P}_{\bar\alpha}^\top
\overline{\Gamma}\,\overline{P}_{\bar\alpha})$,
\begin{equation}\label{ob:compat}
 \Pi_{\operatorname{ran}h'(\bar x)}h(x)=0,\qquad (g(x),W)\in\Omega^k
 \quad\Longrightarrow\quad h(x)=0 .
\end{equation}
\end{itemize}
Equivalently, there exist $c,\epsilon>0$ such that
\begin{equation}\label{ob:faces}
 \dist(x,\mathcal F_W)\le c\big(\|h(x)\|+
       \dist(g(x),\Pi_{\ker W}\mathbb S^k_+\Pi_{\ker W})\big)
\end{equation}
whenever $\|x-\bar x\|<\epsilon$, $W\preceq0$ and
$\|W-\overline{P}_{\bar\alpha}^\top\overline{\Gamma}\,\overline{P}_{\bar\alpha}\|_F<\epsilon$.
If $h=0$ admits a local error bound at $\bar x$, in particular if
there are no equalities, (i) and (ii) alone characterize \eqref{ob:EB}.
\end{theorem}

We first derive (i)--(iii) from \eqref{ob:EB}. Conversely, we use
these conditions to prove \eqref{ob:faces} with a common $c$ and
$\epsilon$ for all the indicated $W$, including nonstationary blocks,
and then deduce \eqref{ob:EB} by \eqref{ob:lift}.

\subsection{Necessity}\label{sec:necessary}
To prove (ii), we perturb the multiplier block so that its kernel
is a small rotation of $\operatorname{ran}R$. The following lemma
shows how to realize this range in $g'(\bar x)(\ker h'(\bar x))$.

\begin{lemma}[Realization of a prescribed range]\label{ob:rot-lemma}
Suppose \eqref{ob:EB} holds. Let $d\in\ker h'(\bar x)$ with
$0\ne R=g'(\bar x)d\in\mathcal R$. For $S=\operatorname{ran}R$
and $r=\dim S$, write $R=\operatorname{diag}(R_1,0)$ on $S\oplus S^\perp$,
where $R_1\succ0$. For all sufficiently small $L\in\mathbb R^{(k-r)\times r}$,
one can choose $d_L\in\ker h'(\bar x)$ and $H_L\in\mathbb S^r_+$ such that
\begin{equation}\label{ob:rotate}
 g'(\bar x)d_L=\begin{bmatrix}
 H_L & H_LL^\top\\ LH_L & LH_LL^\top
 \end{bmatrix},
 \qquad d_L\to d,\quad H_L\to R_1\quad(L\to0).
\end{equation}
\end{lemma}
\begin{proof}
For $L=0$ take $d_0=d$ and $H_0=R_1$. This covers $S=\mathbb R^k$.
By complementarity, $\overline{P}_{\bar\alpha}^\top\overline{\Gamma}\,
\overline{P}_{\bar\alpha}=\operatorname{diag}(0,W_2)$ with
$W_2\in\mathbb S^{k-r}_-$. For $L\ne0$ set
\[
 J_L=\begin{bmatrix}I_r\\L\end{bmatrix},\quad
 K_L=\begin{bmatrix}-L^\top\\ I_{k-r}\end{bmatrix},\quad
 R_L=J_LR_1J_L^\top,\quad
 M_L=K_L(W_2-\|L\|_F I_{k-r})K_L^\top .
\]
Since $W_2-\|L\|_F I_{k-r}\prec0$ and $K_L^\top J_L=0$,
$\operatorname{ran}M_L=\operatorname{ran}K_L$ and
$\ker M_L=\operatorname{ran}J_L$. Hence $(R_L,M_L)\in\Omega^k$ and
$(R_L,M_L)\to(R,\overline{P}_{\bar\alpha}^\top\overline{\Gamma}\,
\overline{P}_{\bar\alpha})$ as $L\to0$.

Fix a sufficiently small $L\ne0$ and return to the original
coordinates of $\mathbb R^k$. For $z_t=\bar x+td$, $t>0$, set
\[
 Y_t=G(z_t)+\overline{P}_{\bar\alpha}(tR_L-g(z_t))\overline{P}_{\bar\alpha}^\top,
 \qquad Z_t=\Psi(Y_t,M_L).
\]
By \eqref{ob:lift}, $q(Y_t)=tR_L$ gives $(Y_t,Z_t)\in\Omega^n$.
As $Z_t\to\overline{P}_{\bar\alpha}M_L\overline{P}_{\bar\alpha}^\top$,
\eqref{ob:EB} applies at $(z_t,Z_t)$ for small $t$. Comparing with
$(Y_t,Z_t)$ and using $g(z_t)=tR+O(t^2)$ and $h(z_t)=O(t^2)$,
we obtain $(x'_t,\Gamma'_t)\in\mathcal F_{\rm g}$ with
\[
 \|(x'_t-z_t,\Gamma'_t-Z_t)\|
 \le\kappa\big(\|h(z_t)\|+\|g(z_t)-tR_L\|_F\big)
 \le\kappa t\|R-R_L\|_F+O(t^2),
\]
where $\kappa$ is independent of $L$.

Thus $(x'_t-\bar x)/t$ is bounded. Along a subsequence let
$(x'_t-\bar x)/t\to d_L$. Then $h'(\bar x)d_L=0$ and
$\|d_L-d\|\le\kappa\|R-R_L\|_F$. By \eqref{ob:lift},
$(g(x'_t)/t,\overline{P}_{\bar\alpha}^\top\Gamma'_t\overline{P}_{\bar\alpha})
\in\Omega^k$. The second component tends to $M_L$, so
$(g'(\bar x)d_L,M_L)\in\Omega^k$. Hence $(g'(\bar x)d_L)K_L=0$,
giving \eqref{ob:rotate} with $H_L$ the leading block.
As $L\to0$, $d_L\to d$ and $H_L\to R_1\succ0$. Thus for small $L$,
$g'(\bar x)d_L$ has the same range as $R_L$ although $H_L$ may differ from $R_1$.
\end{proof}

The off-diagonal and trailing blocks in \eqref{ob:rotate} now yield
the spanning condition.

\begin{theorem}[A necessary spanning condition]\label{ob:rankthm}
If \eqref{ob:EB} holds, then \eqref{ob:rank} holds for every
$0\ne R\in\mathcal R$. In particular, if $\mathcal R$ contains a
rank-one matrix, then $g'(\bar x)(\ker h'(\bar x))=\mathbb S^k$.
\end{theorem}
\begin{proof}
Fix $0\ne R\in\mathcal R$ as in Lemma~\ref{ob:rot-lemma}.
The leading block is free in $R\mathbb S^kR$, so suppose $S^\perp\ne\{0\}$.
For any linear $T:S\to S^\perp$, put $H_\varepsilon=H_{\varepsilon T}$.
By \eqref{ob:rotate}, the subspace on the left of \eqref{ob:rank} contains
\[
 g'(\bar x)d_{\varepsilon T}-\operatorname{diag}(H_\varepsilon,0)
 =\begin{bmatrix}
 0&\varepsilon H_\varepsilon T^\top\\
 \varepsilon T H_\varepsilon&\varepsilon^2 T H_\varepsilon T^\top
 \end{bmatrix}.
\]
Divide by $\varepsilon$ and let $\varepsilon\downarrow0$. By closedness
the subspace contains the matrix with zero diagonal blocks and lower-left
block $TR_1$. Since $T$ is arbitrary and $R_1$ nonsingular, we obtain
all symmetric matrices with zero diagonal blocks.

For each $\varepsilon$ we can therefore subtract the off-diagonal
blocks $\varepsilon TH_\varepsilon$ and its transpose exactly.
Dividing by $\varepsilon^2$ and taking limits gives
$\operatorname{diag}(0,TR_1T^\top)$. For $T=qv^\top$, $q\in S^\perp$,
$0\ne v\in S$, the trailing block is $(v^\top R_1v)qq^\top$.
Such blocks span all symmetric matrices on $S^\perp$, proving
\eqref{ob:rank}. For rank-one $R$,
$R\mathbb S^kR=\operatorname{span}\{R\}\subseteq g'(\bar x)(\ker h'(\bar x))$.
\end{proof}

We next consider the equalities. Behling and Iusem
\cite[Theorem~2 and its proof in the preprint]{BI13} proved the
necessity part of the following lemma using singular coordinates.

\begin{lemma}[Reduction of smooth equalities]\label{ob:equations}
Let $F$ be a $C^1$ mapping between finite-dimensional Euclidean spaces
near $\bar x$ with $F(\bar x)=0$. Then $\dist(x,F^{-1}(0))\le c\|F(x)\|$
near $\bar x$ for some $c>0$ if and only if
$\Pi_{\operatorname{ran}F'(\bar x)}F(x)=0$ implies $F(x)=0$ locally at $\bar x$.
\end{lemma}
\begin{proof}
Suppose the bound holds and $\Pi_{\operatorname{ran}F'(\bar x)}F(x)=0$.
Choose $z\in F^{-1}(0)$ with $\|x-z\|\le2c\|F(x)\|$. Since $z\to\bar x$
and $(I-\Pi_{\operatorname{ran}F'(\bar x)})F'(\bar x)=0$, continuity
of $F'$ along the segment from $z$ to $x$ gives
\[
 \|F(x)\|=\|(I-\Pi_{\operatorname{ran}F'(\bar x)})(F(x)-F(z))\|\le o(1)\|x-z\|
 \quad (x\to\bar x).
\]
Combining the two estimates gives $F(x)=0$ for all such $x$ near $\bar x$.

Conversely, $\Pi_{\operatorname{ran}F'(\bar x)}F$ has surjective derivative
at $\bar x$ as a mapping into $\operatorname{ran}F'(\bar x)$. The implicit
function theorem on a complement of the kernel gives an error bound
for the projected equations. The result follows since the zero sets
agree locally and projection is nonexpansive.
\end{proof}

\begin{proof}[Proof of necessity in Theorem~\ref{ob:character}]
If $k=0$, a nearest complementary pair has positive definite first
component locally, so the complementarity residual is $\|\Gamma\|_F$.
Both bounds reduce to (i), which implies (iii) by Lemma~\ref{ob:equations},
and (ii) is vacuous.

Let $k>0$ and suppose \eqref{ob:EB} holds. Theorem~\ref{ob:rankthm}
gives (ii). For (i), fix $W^-=\overline{P}_{\bar\alpha}^\top
\overline{\Gamma}\,\overline{P}_{\bar\alpha}-\epsilon I_k\prec0$
for small $\epsilon>0$. Subtracting $\overline{P}_{\bar\alpha}g(x)
\overline{P}_{\bar\alpha}^\top$ from $G(x)$ makes its Schur complement
zero without changing $T(G(x))$. Thus the new matrix is complementary
to $\Psi(G(x),W^-)$ by \eqref{ob:lift}. Applying \eqref{ob:EB} at
$(x,\Psi(G(x),W^-))$ gives $(x',\Gamma')\in\mathcal F_{\rm g}$ within
$O(\|h(x)\|+\|g(x)\|_F)$. As $x\to\bar x$, the kernel block of
$\Gamma'$ tends to $W^-\prec0$, so $g(x')=0$ and $x'\in\mathcal Z$.

For (iii), let $(x,W)$ satisfy the premises of \eqref{ob:compat}.
By \eqref{ob:lift} the pair $(x,\Psi(G(x),W))$ satisfies complementarity.
Thus \eqref{ob:EB} gives $h(x')=0$ with $\|x-x'\|\le\kappa\|h(x)\|$.
As in Lemma~\ref{ob:equations},
\[
 \|h(x)\|=\|(I-\Pi_{\operatorname{ran}h'(\bar x)})(h(x)-h(x'))\|
 \le o(1)\|x-x'\|\le o(1)\kappa\|h(x)\|,
\]
so $h(x)=0$.
\end{proof}

\subsection{Sufficiency}\label{sec:sufficient}
\begin{proof}[Proof of sufficiency in Theorem~\ref{ob:character}]
Suppose that (i)--(iii) hold and $k>0$. We first prove
\eqref{ob:faces}. Otherwise, there exist $x_j\to\bar x$ and
$W_j\preceq0$ converging to
$\overline{P}_{\bar\alpha}^\top\overline{\Gamma}\,\overline{P}_{\bar\alpha}$
such that, with $Q_j$ the projection of $g(x_j)$ onto
$\Pi_{\ker W_j}\mathbb S^k_+\Pi_{\ker W_j}$,
\[
 \rho_j:=\|h(x_j)\|+\|g(x_j)-Q_j\|_F>0,\qquad
 \dist(x_j,\mathcal F_{W_j})/\rho_j\to\infty .
\]
Since the face contains zero, nonexpansiveness of the projection gives
\begin{equation}\label{ob:near}
 (Q_j,W_j)\in\Omega^k,\quad \|Q_j-g(x_j)\|_F\le\rho_j,\quad
 t_j:=\|Q_j\|_F\le\|g(x_j)\|_F\to0 .
\end{equation}

To obtain a direction in $\mathcal R$, we use (i) to choose
$z_j\in\mathcal Z\subseteq\mathcal F_{W_j}$ with
$\dist(x_j,\mathcal F_{W_j})\le\|x_j-z_j\|\le2C(\rho_j+t_j)$.
Hence $t_j/\rho_j\to\infty$ and $\|x_j-z_j\|=O(t_j)$.
Along a subsequence let $(x_j-z_j)/t_j\to d$.
Since $\|x_j-\bar x\|/t_j$ may be unbounded, we expand $h,g$
between $z_j$ and $x_j$. Using $h(z_j)=0$, $g(z_j)=0$ and
$\rho_j=o(t_j)$ in \eqref{ob:near} gives
\[
 h'(\bar x)d=0,\quad Q_j/t_j\to R=g'(\bar x)d,\quad
 \|R\|_F=1,\quad R\succeq0,\quad R\overline{P}_{\bar\alpha}^\top\overline{\Gamma}\,\overline{P}_{\bar\alpha}=0 .
\]
Thus $0\ne R\in\mathcal R$. Let $r=\operatorname{rank}R$ and
let the columns of $U_j$ be orthonormal eigenvectors for the $r$
largest eigenvalues of $Q_j$. Pass to a further subsequence with
$U_j\to U$. Since $\lambda_r(Q_j)/t_j\to\lambda_r(R)>0$ and $W_jQ_j=0$,
\begin{equation}\label{ob:gap}
 \operatorname{ran}U=\operatorname{ran}R,\qquad
 U_j^\top Q_jU_j\succeq c t_j I,\qquad W_jU_j=0
\end{equation}
for all large $j$, where $c=\lambda_r(R)/2$.

We use (ii) to correct $Q_j$ only on $\operatorname{ran}U_j$.
Since $U\mathbb S^rU^\top=R\mathbb S^kR$, the linear mapping
$(p,D)\mapsto(h'(\bar x)p,g'(\bar x)p-UDU^\top)$ from $\mathcal X\times\mathbb S^r$
to $\operatorname{ran}h'(\bar x)\times\mathbb S^k$ is surjective.
Indeed, after matching the first component, we can vary $p$ along
$\ker h'(\bar x)$ and apply \eqref{ob:rank}. Fix a linear right
inverse $\mathcal J$. For $(x,U')$ near $(\bar x,U)$ and
$\xi,\eta\in\operatorname{ran}h'(\bar x)\times\mathbb S^k$, set
$(p,D)=\mathcal J\xi$ and solve for $\xi$ in
\[
 \big(\Pi_{\operatorname{ran}h'(\bar x)}h(x+p),\,g(x+p)-U'D(U')^\top\big)=\eta .
\]
The derivative in $\xi$ at $(x,U',\xi)=(\bar x,U,0)$ is the identity.
By the implicit function theorem the local solution is $C^1$ in
$(x,U',\eta)$ and uniformly Lipschitz in $\eta$ on a smaller ball.
For $(x,U')=(x_j,U_j)$ the right-hand side
$(\Pi_{\operatorname{ran}h'(\bar x)}h(x_j),g(x_j))$ gives $\xi=0$.
It differs from $(0,Q_j)$ by at most $\rho_j$. Hence for $\eta=(0,Q_j)$ we obtain
\begin{equation}\label{ob:correction}
 \begin{aligned}
 \|p_j\|+\|D_j\|_F&=O(\rho_j),\qquad
 \Pi_{\operatorname{ran}h'(\bar x)}h(x_j+p_j)=0,\\
 g(x_j+p_j)&=Q_j+U_jD_jU_j^\top .
 \end{aligned}
\end{equation}
By \eqref{ob:gap} and $\rho_j=o(t_j)$, the modified block satisfies
$U_j^\top Q_jU_j+D_j\succeq(ct_j-\|D_j\|_F)I_r\succ0$ for large $j$.
The remaining eigenvalues of $Q_j$ are unchanged. Thus $g(x_j+p_j)\succeq0$
and $g(x_j+p_j)W_j=0$ since $W_jU_j=0$. Now (iii) gives $h(x_j+p_j)=0$.
Hence $x_j+p_j\in\mathcal F_{W_j}$ and \eqref{ob:correction} gives
$\dist(x_j,\mathcal F_{W_j})=O(\rho_j)$, a contradiction.

It remains to derive \eqref{ob:EB} from \eqref{ob:faces}. For
$(x,\Gamma)$ near $(\bar x,\overline{\Gamma})$, let $(Y,Z)$ be a
nearest point in $\Omega^n$ to $(G(x),\Gamma)$ and put
$\rho=\|h(x)\|+\dist((G(x),\Gamma),\Omega^n)$. Since
$\|G(x)-Y\|_F+\|\Gamma-Z\|_F=O(\rho)$, the block
$W=\overline{P}_{\bar\alpha}^\top Z\overline{P}_{\bar\alpha}$ is
near the reference block. By \eqref{ob:lift}, $Z=\Psi(Y,W)$ and
$q(Y)\in\Pi_{\ker W}\mathbb S^k_+\Pi_{\ker W}$. As
$\|g(x)-q(Y)\|_F=O(\rho)$, \eqref{ob:faces} yields $x'\in\mathcal F_W$
with $\|x'-x\|=O(\rho)$. Setting $\Gamma'=\Psi(G(x'),W)$ gives
$(x',\Gamma')\in\mathcal F_{\rm g}$ and
\[
 \|\Gamma'-\Gamma\|_F
 \le \|\Psi(G(x'),W)-\Psi(Y,W)\|_F+\|Z-\Gamma\|_F=O(\rho).
\]
Local Lipschitz continuity of $G,q$ and $\Psi$ makes the estimates
uniform, proving \eqref{ob:EB}. If $h=0$ admits a local error bound,
Lemma~\ref{ob:equations} applied to $h$ gives (iii).
\end{proof}

\subsection{Testing the spanning condition}\label{sec:rank}
When $\mathcal R\ne\{0\}$, it suffices to test \eqref{ob:rank} at one
matrix of minimum nonzero rank. To see this, put $m_\ell=\ell(\ell+1)/2$.
For $0\ne R\in\mathcal R$ of rank $r$, both summands in \eqref{ob:rank}
contain $R$ and the second has dimension $m_r$. Thus \eqref{ob:rank} requires
\begin{equation}\label{ob:dim}
 \dim g'(\bar x)(\ker h'(\bar x))\ge m_k-m_r+1 .
\end{equation}
If $\mathcal R\ne\{0\}$, the largest lower bound occurs at
$r_*=\min\{\operatorname{rank}R:0\ne R\in\mathcal R\}$.
At this rank we also have the reverse inequality.

\begin{proposition}[A rank criterion]\label{ob:mindim}
Suppose that $\mathcal R\ne\{0\}$. Then
\begin{equation}\label{ob:dimension}
 \dim g'(\bar x)(\ker h'(\bar x))\le m_k-m_{r_*}+1 .
\end{equation}
Equality holds if and only if \eqref{ob:rank} holds for some
$R\in\mathcal R$ of rank $r_*$, or equivalently, for every
$0\ne R\in\mathcal R$.
\end{proposition}
\begin{proof}
Fix $0\ne R\in\mathcal R$. Among the nonzero matrices in $\mathcal R$
with range contained in $\operatorname{ran}R$, choose $T$ of minimum
rank $r$. We claim that
\begin{equation}\label{ob:face}
 g'(\bar x)(\ker h'(\bar x))\cap T\mathbb S^kT=\operatorname{span}\{T\}.
\end{equation}
Otherwise, let $H$ in the intersection be independent of $T$.
On $\operatorname{ran}T$ denote their restrictions by $H_1,T_1$.
Changing the sign of $H$ if necessary, take
$\lambda=\lambda_{\max}(T_1^{-1/2}H_1T_1^{-1/2})>0$.
Then $T-H/\lambda$ is nonzero, positive semidefinite and singular
on $\operatorname{ran}T$. It remains complementary to the reference
block since its range lies in $\operatorname{ran}T$. This contradicts
the minimality of $r$.

By \eqref{ob:face}, the sum of the two subspaces has dimension
$\dim g'(\bar x)(\ker h'(\bar x))+m_r-1\le m_k$. As $r\ge r_*$, we
obtain \eqref{ob:dimension} (cf.\ \cite[Theorem~2.1(1)]{Pataki98}).
If equality holds, then $r=r_*$ and the sum is $\mathbb S^k$.
Since $T\mathbb S^kT\subseteq R\mathbb S^kR$, \eqref{ob:rank} holds
for the arbitrary $R$ chosen above. Conversely, if \eqref{ob:rank}
holds for some $R$ of rank $r_*$, equality follows from \eqref{ob:dim}.
\end{proof}

To avoid computing $r_*$, we use the common kernel
$\ker G(\bar x)\cap\ker\overline{\Gamma}$. In the fixed coordinates
of $\ker G(\bar x)$, its orthonormal basis is given by the columns
of $\overline{P}_{\bar\alpha}^\top P_\beta$.

\begin{theorem}[Subspaces satisfying the spanning condition]\label{ob:class}
Condition~\eqref{ob:rank} holds for every $0\ne R\in\mathcal R$ if
and only if one of the following mutually exclusive alternatives holds.
\begin{itemize}
\item[\normalfont (I)] $\mathcal R=\{0\}$.
\item[\normalfont (II)] $\mathcal R\ne\{0\}$ and $g'(\bar x)(\ker h'(\bar x))=\mathbb S^k$.
\item[\normalfont (III)] The common kernel has dimension $|\beta|\ge2$ and
\begin{equation}\label{ob:line}
 \begin{aligned}
 g'(\bar x)(\ker h'(\bar x))+\overline{P}_{\bar\alpha}^\top P_\beta\mathbb S^{|\beta|}P_\beta^\top\overline{P}_{\bar\alpha}
    &=\mathbb S^k,\\
 g'(\bar x)(\ker h'(\bar x))\cap \overline{P}_{\bar\alpha}^\top P_\beta\mathbb S^{|\beta|}P_\beta^\top\overline{P}_{\bar\alpha}
    &=\operatorname{span}\{R_0\},
 \end{aligned}
\end{equation}
where $R_0$ has range $\ker(\overline{\Gamma}\,\overline{P}_{\bar\alpha})$ and is positive
definite on this subspace.
\end{itemize}
In case \textup{(III)}, $\mathcal R=\mathbb R_+ R_0$,
$r_*=|\beta|$ and $m_k-\dim g'(\bar x)(\ker h'(\bar x))=m_{|\beta|}-1$.
\end{theorem}
\begin{proof}
Suppose \eqref{ob:rank} holds for every $0\ne R\in\mathcal R$ and
neither (I) nor (II) holds. A rank-one $R$ would give
$R\mathbb S^kR=\operatorname{span}\{R\}$ and hence (II). Thus $r_*\ge2$.
Now take any $0\ne R\in\mathcal R$. Since
$\operatorname{ran}R\subseteq\ker(\overline{\Gamma}\,\overline{P}_{\bar\alpha})$,
\eqref{ob:rank} gives the first equality in \eqref{ob:line}.
By Proposition~\ref{ob:mindim} the intersection in \eqref{ob:line}
has dimension $(m_k-m_{r_*}+1)+m_{|\beta|}-m_k=m_{|\beta|}-m_{r_*}+1$.

We claim that $r_*=|\beta|$. Identify the second summand in \eqref{ob:line}
with $\mathbb S^{|\beta|}$ via $\overline{P}_{\bar\alpha}^\top P_\beta$.
Since $\mathcal R$ contains a matrix of positive trace, imposing trace
one on the intersection gives an affine space of codimension $m_{r_*}$
whose positive semidefinite part is nonempty and bounded. If
$|\beta|\ge r_*+1$, Barvinok's theorem \cite[Theorem~1.2]{Barvinok01}
with $p=r_*-1\ge1$ and $\binom{p+2}{2}=m_{r_*}$ yields a matrix in
$\mathcal R$ of trace one and rank at most $p$, a contradiction.
Thus $r_*=|\beta|$ and any $0\ne R_0\in\mathcal R$ spans the
intersection and is positive definite on $\ker(\overline{\Gamma}\,\overline{P}_{\bar\alpha})$.

Conversely, \eqref{ob:rank} is vacuous in (I) and holds in (II).
In (III), $\mathcal R=\mathbb R_+R_0$ and $R\mathbb S^kR$ is the
second summand in \eqref{ob:line} for every $0\ne R\in\mathcal R$.
This proves \eqref{ob:rank}. Since $m_{|\beta|}>1$, the second equality
in \eqref{ob:line} excludes (II).
\end{proof}

It remains to determine which of \eqref{ob:zero} and \eqref{ob:compat}
are needed in each case.

\begin{corollary}\label{ob:bycase}
In each case of Theorem~\ref{ob:class}, \eqref{ob:EB} is equivalent
to the corresponding condition below.
\begin{itemize}
\item[\normalfont (I)] The system $h(x)=0$, $g(x)=0$ admits the error bound \eqref{ob:zero}.
\item[\normalfont (II)] The projected equalities and complementarity imply $h(x)=0$ as in \eqref{ob:compat}.
\item[\normalfont (III)] Both \eqref{ob:zero} and \eqref{ob:compat} hold.
\end{itemize}
\end{corollary}
\begin{proof}
In (I), $k=0$ is covered by Theorem~\ref{ob:character}. For $k>0$,
\eqref{ob:zero} and failure of \eqref{ob:faces} would give a matrix of
unit norm in $\mathcal R$ by the first part of the sufficiency proof.
In (II), $(\Pi_{\operatorname{ran}h'(\bar x)}h,g)'(\bar x)$ maps onto
$\operatorname{ran}h'(\bar x)\times\mathbb S^k$. The implicit function
theorem gives an error bound for the projected system, whose zero
set agrees locally with $\mathcal Z$ by \eqref{ob:compat} with
$W=\overline{P}_{\bar\alpha}^\top\overline{\Gamma}\,\overline{P}_{\bar\alpha}$.
This gives \eqref{ob:zero}. The rest follows from Theorem~\ref{ob:character}.
\end{proof}

\begin{example}[A one-dimensional cone of complementary blocks]\label{ex:sharp}
For $s,v\in\mathbb R$, $u\in\mathbb R^2$, minimize $v$ subject to
$G(s,u,v)=\left[\begin{smallmatrix}sI_2&u\\u^\top&v\end{smallmatrix}\right]\succeq0$.
The origin is a minimizer with multiplier $-E_{33}$, giving case (III).
Indeed, the derivative image contains arbitrary cross blocks and
last diagonal entries, and its intersection with the leading block
space is $\operatorname{span}\{\operatorname{diag}(I_2,0)\}$.
Since $G$ is linear and there are no equalities, \eqref{ob:EB} follows
from Corollary~\ref{ob:bycase}.
\end{example}

\begin{example}[Identical derivatives and different joint error bounds]\label{ex:kkt-split-background}
For either mapping in \eqref{eq:two}, $g=G_i$ and
$\operatorname{ran}G_i'(0)=\operatorname{span}\{I_2\}$. We have case
(III) with $\mathcal R=\mathbb R_+I_2$ at $\Gamma=0$ and case (I)
at $0\ne\Gamma\preceq0$. In both cases \eqref{ob:EB} reduces to
\eqref{ob:zero} since there are no equalities. The line
$G_0^{-1}(0)=\{x_1=0\}$ satisfies \eqref{ob:zero}, whereas
$G_1^{-1}(0)=\{0\}$ and $\|G_1(0,t)\|_F=t^2$. Thus \eqref{ob:EB} holds
for $G_0$ and fails for $G_1$ at every $(0,\Gamma)$ with $\Gamma\preceq0$.
For the objective $\|x\|^2/2$, the zero pair is a KKT pair for both
constraints. For $G_0$, the sufficient conditions in
\cite[Proposition~2.3(i)]{DSYe14} and \cite[Proposition~5.3]{FIJ25}
fail at this pair. Indeed, near $(0,-tI_2)$ for $t>0$,
$\Omega^2$ coincides with $\{0\}\times\mathbb S^2_{--}$.
Thus $(D,0)$ with $D=\operatorname{diag}(1,-1)$ is a regular normal
there and, on letting $t\downarrow0$, a limiting normal at $(0,0)$.
Yet $G_0'(0)^*D=(\operatorname{tr}D,0)=0$.
\end{example}

\begin{example}[Dependent equalities]\label{ex:redundancy}
In case (II) the implication \eqref{ob:compat} can fail even when
\eqref{ob:zero} holds. Take $h(x)=x^2$, $G(x)=x$ and $f=0$ at the
origin with both multipliers zero. Then $\mathcal Z=\{0\}$,
$\mathcal R=\mathbb R_+$ and $G'(0)(\ker h'(0))=\mathbb R$.
But $h'(0)=0$, so $(x,0)$ violates \eqref{ob:compat} for $x>0$.
The joint residual is $x^2$ and the distance to $\mathcal F_{\rm g}$ is $x$.
\end{example}

The characterization in Theorem~\ref{ob:character} is independent of
the objective function. At a KKT point, however, the cone $\mathcal R$
has a direct interpretation in terms of perturbations of the objective.

\section{Multiplier structure and primal--dual stability}\label{sec:kkt-split}
Fix $(\bar x,\bar y,\overline{\Gamma})\in S(0)$. To interpret
\eqref{ob:rank}, we first study the multipliers at $\bar x$ as
the objective gradient varies.

\subsection{Critical directions and changes in the objective gradient}\label{sec:mult-set}
For $a=a_1$ in \eqref{eq:KKT-NLSDP-p}, define
\[
 M_{\bar x}(a,b)=\{(y,\Gamma):\nabla_xL(\bar x,y,\Gamma)=a,\
                          \Gamma\in N_K(G(\bar x)-b)\}.
\]
Then $M_{\bar x}(0,0)=\mathcal M(\bar x)$. With the constraints fixed,
$\bar x$ remains stationary for $f-\langle a,\cdot\rangle$ if and only if
\[
 a\in\operatorname{dom} M_{\bar x}(\cdot,0)
 =\nabla f(\bar x)+h'(\bar x)^*\mathbb R^e+G'(\bar x)^*N_K(G(\bar x)).
\]
Define the matrix and primal critical cones by
\[
 \mathcal C_K=T_K(G(\bar x))\cap\overline{\Gamma}^{\perp},\qquad
 \mathcal C_0=\{d:h'(\bar x)d=0,\ G'(\bar x)d\in\mathcal C_K\}.
\]
The attainable tilts determine both $\mathcal C_0$ and $\mathcal R$. In fact,
\begin{equation}\label{split:critical-image}
 \mathcal C_0=N_{\operatorname{cl}(\operatorname{dom} M_{\bar x}(\cdot,0))}(0),
 \qquad g'(\bar x)(\mathcal C_0)=\mathcal R .
\end{equation}
Indeed, $\langle a,d\rangle\le0$ for all attainable $a$ amounts to
$h'(\bar x)d=0$, $G'(\bar x)d\in T_K(G(\bar x))$ and $\langle\nabla f(\bar x),d\rangle\le0$.
Stationarity gives $\langle\nabla f(\bar x),d\rangle
=-\langle\overline{\Gamma},G'(\bar x)d\rangle\ge0$, proving the first equality.
The tangent condition is $g'(\bar x)d\succeq0$ by compression and,
conversely, by correcting the Schur complement of $G(\bar x)+tG'(\bar x)d$
by $O(t^2)$. Orthogonality to $\overline{\Gamma}$ restricts this
compression to the common kernel. Thus in the basis $P$ of
$G(\bar x)+\overline{\Gamma}$,
\[
 \mathcal C_K=\{U\in\mathbb S^n:P_\beta^\top UP_\beta\succeq0,\
                  P_\beta^\top UP_\gamma=0,\ P_\gamma^\top UP_\gamma=0\}.
\]
This proves the second identity by \eqref{ob:R}. Thus $\mathcal C_0$
and $\mathcal R$ are independent of the choice of multiplier.

We first identify when the spanning condition is vacuous. Recall
that $(y,\Gamma)\in\mathcal M(\bar x)$ is strictly complementary if
$\operatorname{rank}G(\bar x)+\operatorname{rank}\Gamma=n$.

\begin{proposition}\label{ob:separation}
$\mathcal M(\bar x)$ contains a strictly complementary multiplier
if and only if $\mathcal R=\{0\}$, or equivalently $\mathcal C_0$
is a subspace. Then $\mathcal C_0=\ker h'(\bar x)\cap\ker g'(\bar x)$.
\end{proposition}
\begin{proof}
For $k=0$ the assertions are immediate. For $k>0$ the negative
definite block of a strictly complementary multiplier is orthogonal
to every $g'(\bar x)d$, $d\in\mathcal C_0$, by stationarity.
Thus $\mathcal R=\{0\}$ by \eqref{split:critical-image}. Conversely,
if the affine space $h'(\bar x)^*y+g'(\bar x)^*W=-\nabla f(\bar x)$
misses $\mathbb R^e\times\mathbb S^k_{--}$, separate it from this
open cone. A nonzero separating functional bounded above on the
cone has the form $(0,R)$ with $R\succeq0$. It is constant on the
affine space, with value zero since the space meets the closure
of the cone. Hence $(0,R)\in\operatorname{ran}(h,g)'(\bar x)$ and
$R$ is orthogonal to the reference block, giving $0\ne R\in\mathcal R$.
If $\mathcal C_0$ is a subspace, so is its image $\mathcal R$,
which is pointed and hence zero. Conversely, $\mathcal R=\{0\}$
gives $\mathcal C_0=\ker h'(\bar x)\cap\ker g'(\bar x)$.
\end{proof}

For comparison with $\mathcal M(\bar x)$, we use the weaker condition
\begin{equation}\label{split:weak}
 \mathcal R=\{0\}\quad\text{or}\quad
 g'(\bar x)(\ker h'(\bar x))+R\mathbb S^kR=\mathbb S^k
 \quad\text{for some }0\ne R\in\mathcal R .
\end{equation}
In \eqref{split:weak}, $R$ need not have minimum nonzero rank.
By Proposition~\ref{ob:mindim}, testing one such minimum-rank matrix
is equivalent to testing all nonzero $R\in\mathcal R$ (see Example~\ref{ex:crsc}).

The strict Robinson constraint qualification (SRCQ) at the reference
triple requires $(h,G)'(\bar x)\mathcal X+\{0\}\times\mathcal C_K
=\mathbb R^e\times\mathbb S^n$. Replacing $\mathcal C_K$ by
$T_K(G(\bar x))$ gives Robinson CQ. We call
\begin{equation}\label{split:reduced}
 (h,G)'(\bar x)\mathcal X+\{0\}\times\mathcal C_K
 =\operatorname{ran}h'(\bar x)\times\mathbb S^n
\end{equation}
the reduced SRCQ.

\begin{proposition}\label{split:dichotomy}
Condition~\eqref{split:weak} holds if and only if $\mathcal M(\bar x)$
contains a strictly complementary multiplier or the reduced SRCQ
\eqref{split:reduced} holds at $(\bar x,\bar y,\overline{\Gamma})$.
\end{proposition}
\begin{proof}
By Proposition~\ref{ob:separation} it suffices to consider
$\mathcal R\ne\{0\}$. Put $W=\overline{P}_{\bar\alpha}^\top
\overline{\Gamma}\,\overline{P}_{\bar\alpha}$.
The compression of $\mathcal C_K$ to $\ker G(\bar x)$ ranges over
the face exposed by $W$, with the other blocks free. Matching the
equality component first, we see that \eqref{split:reduced} amounts to
\begin{equation}\label{split:sum}
 g'(\bar x)(\ker h'(\bar x))+\Pi_{\ker W}\mathbb S^k_+\Pi_{\ker W}=\mathbb S^k.
\end{equation}
Suppose $0\ne R\in\mathcal R$ satisfies \eqref{ob:rank}. Each
$D\in R\mathbb S^kR$ equals $(D+tR)-tR$, where $D+tR$ belongs to
the face in \eqref{split:sum} for large $t$ and $-tR\in g'(\bar x)(\ker h'(\bar x))$.
This proves \eqref{split:sum}.
Conversely, write $-\Pi_{\ker W}=g'(\bar x)d+Q$ by \eqref{split:sum},
with $h'(\bar x)d=0$ and $Q$ in the face. Then
$R=-g'(\bar x)d=\Pi_{\ker W}+Q\in\mathcal R$ has range $\ker W$,
giving \eqref{ob:rank}.
\end{proof}

Under the reduced SRCQ the matrix
component of the multiplier is unique.

\begin{corollary}\label{ob:vertcor}
Under \eqref{split:weak}, if there is no strictly complementary multiplier, then
\begin{equation}\label{ob:vert}
 \left.\begin{aligned}
 h'(\bar x)^*v+G'(\bar x)^*V&=0,\\
 (0,V)&\in T_{\Omega^n}(G(\bar x),\overline{\Gamma})
 \end{aligned}\right\}
 \quad\Longrightarrow\quad V=0,\quad h'(\bar x)^*v=0 .
\end{equation}
In particular $\mathcal M(\bar x)=(\bar y+\ker h'(\bar x)^*)\times\{\overline{\Gamma}\}$.
\end{corollary}
\begin{proof}
By Proposition~\ref{prop:T_Omega-formula}, the tangent condition
amounts to $G(\bar x)V=0$ and $P_\beta^\top VP_\beta\preceq0$, i.e.,
$V\in\mathcal C_K^\circ$. Replacing $v$ by its projection onto
$\operatorname{ran}h'(\bar x)$ preserves $h'(\bar x)^*v$. The projected
pair lies in the polar of the left side of \eqref{split:reduced} and
in the space on the right, so it vanishes by Proposition~\ref{split:dichotomy}.
For $(y,\Gamma)\in\mathcal M(\bar x)$, convexity gives the premises
of \eqref{ob:vert} for $(y-\bar y,\Gamma-\overline{\Gamma})$.
\end{proof}

\begin{proposition}[Independence of the reference multiplier]\label{prop:all-eb}
For fixed $f$ and $\bar x$, if \eqref{ob:EB} holds at one multiplier in
$\mathcal M(\bar x)$, then it holds at every multiplier in that set.
The same assertion holds for \eqref{split:weak}.
\end{proposition}
\begin{proof}
If a strictly complementary multiplier exists, Proposition~\ref{ob:separation}
gives case (I) for every multiplier. Then \eqref{split:weak} holds
and \eqref{ob:EB} reduces to \eqref{ob:zero} by Corollary~\ref{ob:bycase}.
Otherwise, either hypothesis implies \eqref{split:weak}, so the matrix
multiplier is unique by Corollary~\ref{ob:vertcor}. Neither condition
depends on $y$.
\end{proof}

\subsection{Stability under linear perturbations of the objective}\label{sec:tilt}
To see how a tilt can select a prescribed range, fix $0\ne R\in\mathcal R$
and let $W=\overline{P}_{\bar\alpha}^\top\overline{\Gamma}\,
\overline{P}_{\bar\alpha}-\epsilon\Pi_{\ker R}$ for small $\epsilon>0$.
Then $\ker W=\operatorname{ran}R$ and $W$ is a multiplier block at
$\bar x$ for $a=\nabla_xL(\bar x,\bar y,\overline{P}_{\bar\alpha}W
\overline{P}_{\bar\alpha}^\top)$. For this tilt, the reduced SRCQ
\eqref{split:sum} at this block is precisely \eqref{ob:rank} for $R$,
by the shift $D\mapsto D+tR$ in Proposition~\ref{split:dichotomy}.

For a mapping $H$ and $\bar z\in H(0)$, the Aubin property at $0$ for
$\bar z$ means that for some $c>0$ and a neighborhood $V$ of $\bar z$,
\[
 H(a)\cap V\subset H(a')+c\|a-a'\|\mathbb B
 \qquad(a,a'\ \text{near }0).
\]
For the property relative to the domain, we restrict both parameters
to $\operatorname{dom}H$. The infimum of such $c$ is the relative
Aubin modulus. For $M_{\bar x}(\cdot,0)$ we thus compare only tilts
that keep $\bar x$ stationary, starting from any nearby multiplier.

\begin{proposition}\label{prop:relative}
Condition~\eqref{ob:rank} holds for every $0\ne R\in\mathcal R$ if
and only if $M_{\bar x}(\cdot,0)$ has the Aubin property relative to
its domain at $0$ for $(\bar y,\overline{\Gamma})$.
\end{proposition}
\begin{proof}
For $\lambda=(y,\Gamma)\in M_{\bar x}(a,0)$ near
$(\bar y,\overline{\Gamma})$, write the critical cones as
\[
 \mathcal C_K(\Gamma)=N_{N_K(G(\bar x))}(\Gamma),\qquad
 \mathcal C_0(a)=N_{\operatorname{cl}(\operatorname{dom}M_{\bar x}(\cdot,0))}(a).
\]
Indeed, $\mathcal C_K(\Gamma)=T_K(G(\bar x))\cap\Gamma^\perp$ and
\eqref{split:critical-image} applied to $f-\langle a,\cdot\rangle$
gives $\mathcal C_0(a)=\{d:h'(\bar x)d=0,\ G'(\bar x)d\in\mathcal C_K(\Gamma)\}$.
Throughout the proof $\mathcal R$ refers to the original KKT triple.

Apply Theorem~\ref{ob:character} at zero to $h'(\bar x)d=0$,
$g'(\bar x)d\succeq0$ with reference block
$\overline{P}_{\bar\alpha}^\top\overline{\Gamma}\,\overline{P}_{\bar\alpha}$.
The pseudoinverse gives (i) for $h'(\bar x)d=0$, $g'(\bar x)d=0$,
and (iii) holds since projection leaves $h'(\bar x)d$ unchanged.
Thus the spanning condition (ii) is equivalent, by homogeneity, to
\begin{equation}\label{eq:linface}
 \dist(d,\mathcal C_0(a))\le c\,\dist\big((h,G)'(\bar x)d,\{0\}\times\mathcal C_K(\Gamma)\big)
 \qquad(d\in\mathcal X)
\end{equation}
with the same $c>0$ for all nearby $(a,\lambda)$ in the graph of
$M_{\bar x}(\cdot,0)$. Indeed, for $W=\overline{P}_{\bar\alpha}^\top
\Gamma\overline{P}_{\bar\alpha}$,
\[
 \dist(G'(\bar x)d,\mathcal C_K(\Gamma))=
 \dist(g'(\bar x)d,\Pi_{\ker W}\mathbb S^k_+\Pi_{\ker W})
\]
since all other blocks are free. Every nearby $W\preceq0$ occurs by
taking $y=\bar y$ and $\Gamma=\overline{P}_{\bar\alpha}W\overline{P}_{\bar\alpha}^\top$.
Thus \eqref{eq:linface} is the uniform estimate \eqref{ob:faces} for
this system with the Euclidean norm in place of the sum of residuals.

Suppose the relative Aubin estimate holds with constant $c$.
To derive \eqref{eq:linface}, it suffices to assume this estimate
when both tilts admit nearby multipliers. We shall use this observation
in Theorem~\ref{thm:tilt}. For any attainable $a'$, choose
$\lambda'\in M_{\bar x}(a',0)$, possibly far from $\lambda$.
Then $(1-t)\lambda+t\lambda'$ belongs to $M_{\bar x}(a+t(a'-a),0)$
by convexity and is near $\lambda$ for small $t>0$. The estimate
therefore gives a multiplier $(y_t,\Gamma_t)$ at this intermediate
tilt within $ct\|a'-a\|$ of $\lambda$. For $U\in\mathcal C_K(\Gamma)$
we have $\langle U,\Gamma_t-\Gamma\rangle\le0$. Subtracting the
stationarity equations and pairing with $d$ gives
\[
 \begin{aligned}
 t\langle d,a'-a\rangle
 &\le\langle (h,G)'(\bar x)d-(0,U),(y_t-y,\Gamma_t-\Gamma)\rangle\\
 &\le ct\|a'-a\|\,\|(h,G)'(\bar x)d-(0,U)\|.
 \end{aligned}
\]
Divide by $t$ and take the infimum over $U$. Since the domain is convex,
the nonnegative multiples of $a'-a$ for attainable $a'$ are dense in
$\mathcal C_0(a)^\circ$. The identity
$\dist(d,\mathcal C_0(a))=\sup_{w\in\mathcal C_0(a)^\circ\cap\mathbb B}\langle d,w\rangle$
now yields \eqref{eq:linface} with the same $c$.

Conversely, assume \eqref{eq:linface} and fix $0<\sigma<1/c$.
For any attainable $a'$ near zero, minimize
\[
 \|\nabla_xL(\bar x,y',\Gamma')-a'\|+
 \sigma\|(y',\Gamma')-\lambda\|
 \quad\text{over }(y',\Gamma')\in\mathbb R^e\times N_K(G(\bar x)).
\]
Coercivity gives a minimizer $\lambda_*=(y_*,\Gamma_*)$. Comparison
with $\lambda$ yields $\|\lambda_*-\lambda\|\le\|a-a'\|/\sigma$.
For fixed $\sigma$ we may thus shrink the neighborhoods so that
\eqref{eq:linface} applies at $(a_*,\lambda_*)$, where
$a_*=\nabla_xL(\bar x,y_*,\Gamma_*)$.
If $a_*\ne a'$, then $d=(a'-a_*)/\|a'-a_*\|$ belongs to
$\mathcal C_0(a_*)^\circ$ since $a'$ is attainable. The gradient
of the first term at $\lambda_*$ is $-(h,G)'(\bar x)d$.
The convex optimality condition gives
\[
 (h,G)'(\bar x)d\in\{0\}\times\mathcal C_K(\Gamma_*)+\sigma\mathbb B.
\]
Hence $1=\dist(d,\mathcal C_0(a_*))\le c\sigma<1$, a contradiction.
Thus $\lambda_*\in M_{\bar x}(a',0)$ and $1/\sigma$ is a relative
Aubin constant. Letting $\sigma\uparrow1/c$ shows that the relative
Aubin modulus equals the infimum of the uniform constants in
\eqref{eq:linface}.
\end{proof}

The equivalence with \eqref{eq:linface} also follows from
\cite[Theorem~2.3, (19) of the preprint]{MLYY}. The estimate extends
to the closure of the domain by approximating $a'$ and taking a
cluster point of the bounded multipliers. The graph is closed and
unchanged by restriction to this closed convex set. Its normals at
$(a,\lambda)$ are the pairs $(d,-\eta)$ with
$(h,G)'(\bar x)d-\eta\in\{0\}\times\mathcal C_K(\Gamma)$.
The tangent cone to the closure at $a$ is $\mathcal C_0(a)^\circ$,
so the projected norm in (19) is $\dist(d,\mathcal C_0(a))$.
Minimizing $\|\eta\|$ gives \eqref{eq:linface}, which Theorem~\ref{ob:character}
reduces to the spanning condition at the reference point.

We next allow the minimizer to vary with the tilt. In \eqref{eq:two}
the two mappings $M_0(\cdot,0)$ coincide. Yet for $a=(0,t)$, $t\ne0$,
the multiplier $-I_2/2$ remains valid at $(0,t)$ only for $G_0$.
To study this difference, consider the localized problem
\begin{equation}\label{eq:tilted}
 \min\{f(x)-\langle a,x\rangle:x\in\mathcal F,\ \|x-\bar x\|\le\epsilon\}.
\end{equation}
Recall that $\bar x$ is \emph{tilt-stable} \cite[Definition~1.1]{PR98}
if for some $\epsilon>0$ the solution $m(a)$ of \eqref{eq:tilted}
is unique and Lipschitz continuous near zero with $m(0)=\bar x$.
For the optimal primal--dual pairs, define
\[
 S_{\rm opt}^\epsilon(a)=\big\{(x,y,\Gamma)\in S(a,0,0):
                      x\ \text{solves \eqref{eq:tilted}}\big\}.
\]
The ball only localizes the minimum. We retain the multipliers of
the original constraints. In nonlinear programming, Kruger, Minchenko
and Outrata \cite[Theorem~5 and Proposition~2]{KMO} used calmness of an
auxiliary mapping to estimate the coderivative of the KKT solution
mapping. For NLSDP the Aubin property of $S$ under full perturbations
at a local minimizer requires nondegeneracy \cite[Theorem~4.1]{CCSZ}.
See also \cite[Theorem~5.1]{MTW} for tilt stability in that setting.
Here the constraints stay fixed and multipliers may be nonunique.

Adding $\rho\|x-\bar x\|^2/2$ to the objective controls its curvature
without changing $\mathcal M(\bar x)$. The regularized KKT mapping is
\[
 S_\rho(a)=\{(x,y,\Gamma):(x,y,\Gamma)\in S(a-\rho(x-\bar x),0,0)\}.
\]

\Needspace{8\baselineskip}
\begin{theorem}[Stability under objective perturbations]\label{thm:tilt}
Let $(\bar x,\bar y,\overline{\Gamma})\in S(0)$.
\par\noindent\textup{(a)} Fix $\rho>0$ such that
$\nabla^2_{xx}L(\bar x,\bar y,\overline{\Gamma})+\rho I\succ0$.
Then $S_\rho$ has the Aubin property at $0$ for
$(\bar x,\bar y,\overline{\Gamma})$ if and only if the joint error
bound \eqref{ob:EB} holds at $(\bar x,\overline{\Gamma})$.
\par\noindent\textup{(b)} Suppose $\bar x$ is a local minimizer.
Then $\bar x$ is tilt-stable and \eqref{ob:EB} holds at
$(\bar x,\overline{\Gamma})$ if and only if, for some $\epsilon>0$,
$S_{\rm opt}^\epsilon$ has the Aubin property at $0$ for
$(\bar x,\bar y,\overline{\Gamma})$.
\end{theorem}
\begin{proof}
Fix $\rho$ as in (a). For all nearby $(x,y,\Gamma)\in S_\rho(a)$,
$x$ uniquely minimizes $f-\langle a,\cdot\rangle+\rho\|\cdot-\bar x\|^2/2$
over $\mathcal F$ in a common ball about $\bar x$. Indeed, by
continuity of its Hessian the regularized Lagrangian is uniformly
strongly convex there. It is stationary at $x$ and bounds the
regularized objective from below on $\mathcal F$ with equality at $x$.

\emph{Sufficiency in (a).}
For a $C^1$ mapping $\Phi$ restricted to a locally closed set $D$,
the inverse has the Aubin property at $\Phi(z)$ for $z\in D$ if and
only if $\Phi'(z)^*u\in N_D(z)$ implies $u=0$. Indeed,
$(z,a)\mapsto(z,a-\Phi(z))$ takes the graph of $\Phi|_D$ onto
$D\times\{0\}$. Thus $(0,u)$ is normal to the graph at $(z,\Phi(z))$
precisely when $\Phi'(z)^*u\in N_D(z)$, and the criterion follows
from \cite[Theorems~3E.7 and~4C.2]{DoRo14}.

Here $S_\rho$ is the inverse of
$\Phi(x,y,\Gamma)=\nabla_xL(x,y,\Gamma)+\rho(x-\bar x)$ restricted
to $D=\{(x,y,\Gamma):(x,\Gamma)\in\mathcal F_{\rm g}\}$.
Suppose \eqref{ob:EB} holds. This is metric subregularity of
$(x,y,\Gamma)\mapsto(h(x),G(x),\Gamma)-(\{0\}\times\Omega^n)$
at the reference triple for zero. If $\Phi'(\bar x,\bar y,\overline{\Gamma})^*u$
belongs to $N_D(\bar x,\bar y,\overline{\Gamma})$, the inverse image
normal estimate \cite[Theorem~4.1]{HJO} gives
\[
 \begin{aligned}
 (\nabla^2_{xx}L(\bar x,\bar y,\overline{\Gamma})+\rho I)u
 &=h'(\bar x)^*v+G'(\bar x)^*U,\qquad h'(\bar x)u=0,\\
 (U,G'(\bar x)u)&\in N_{\Omega^n}(G(\bar x),\overline{\Gamma})
 \end{aligned}
\]
for some $v,U$. We claim that $\langle U,V\rangle\le0$ for every
$(U,V)$ normal to $\Omega^n$. It suffices to consider regular normals.
In the coordinates $(X+\Gamma,X-\Gamma)$ the set $\Omega^n$ is the
graph of the nonexpansive mapping $2\Pi_K-I$. An increment $t(U+V)$
in the first coordinate induces an increment of norm at most
$t\|U+V\|_F$ in the second. The regular normal inequality thus gives
\[
 o(t)\ \ge\ \tfrac t2\|U+V\|_F\big(\|U+V\|_F-\|U-V\|_F\big)
 \qquad(t\downarrow0).
\]
Hence $\|U+V\|_F\le\|U-V\|_F$, proving the claim. Pairing the first
equation with $u$ now gives
$\langle u,(\nabla^2_{xx}L(\bar x,\bar y,\overline{\Gamma})+\rho I)u\rangle
=\langle U,G'(\bar x)u\rangle\le0$, so $u=0$.

\emph{Necessity in (a).}
Suppose $S_\rho$ has the Aubin property. We verify the conditions of
Theorem~\ref{ob:character}. For (ii), take $\lambda\in M_{\bar x}(a,0)$
and $\lambda'\in M_{\bar x}(a',0)$ near $(\bar y,\overline{\Gamma})$.
Apply the Aubin estimate from $(\bar x,\lambda)$ at $a$ to $a'$.
Since $(\bar x,\lambda')\in S_\rho(a')$, the resulting triple has
primal component $\bar x$ by uniqueness of the regularized minimizer.
This gives the two-point estimate for $M_{\bar x}(\cdot,0)$ when both
tilts admit nearby multipliers, which suffices for (ii) by the
interpolation argument in Proposition~\ref{prop:relative}.

To recover (i) and (iii), we use \eqref{ob:lift} and
$q'(G(x))^*W=\Psi(G(x),W)$. Put $F=(h,g)$, $\nu=(y,W)$ and
$\bar\nu=(\bar y,\overline{P}_{\bar\alpha}^\top\overline{\Gamma}\,
\overline{P}_{\bar\alpha})$. Compression and lifting are locally
Lipschitz inverses on the graph. Hence the inverse of
\[
 (x,y,W)\mapsto\nabla f(x)+\rho(x-\bar x)+F'(x)^*\nu
 \quad\text{on }\{(x,y,W):h(x)=0,\ (g(x),W)\in\Omega^k\}
\]
has the Aubin property at $0$ for $(\bar x,\bar\nu)$. The reduced
regularized Lagrangian remains uniformly strongly convex locally.
Indeed, $\langle\bar\nu,F(x)\rangle-\langle\bar y,h(x)\rangle-
\langle\overline{\Gamma},G(x)\rangle$ is nonnegative by \eqref{ob:schur}
and vanishes at $\bar x$, so its Hessian there is positive semidefinite.

We modify only the stationarity equation. For an orthogonal projector
$\Pi$ whose range contains $\operatorname{ran}F'(\bar x)$, replace
$\nu$ by $\bar\nu+\Pi(\nu-\bar\nu)$. The omitted term
$F'(x)^*(I-\Pi)(\nu-\bar\nu)$ and its derivative vanish at
$(\bar x,\bar\nu)$ since $F'(\bar x)^*(I-\Pi)=0$. With the domain
unchanged, the same normal cone criterion gives the Aubin property
of the modified inverse.

For a nearby trial pair $(x,\nu)$, possibly outside this domain, set
\[
 a=\nabla f(x)+\rho(x-\bar x)+F'(x)^*(\bar\nu+\Pi(\nu-\bar\nu)).
\]
For any nearby solution $(x',\nu')$, $\nu'=(y',W')$, of the modified
system at $a$, the two functions
\[
 z\mapsto f(z)+\tfrac{\rho}{2}\|z-\bar x\|^2-\langle a,z\rangle
       +\langle\bar\nu+\Pi(\eta-\bar\nu),F(z)\rangle
 \qquad(\eta=\nu,\nu')
\]
are stationary at $x$ and $x'$, respectively. The projected
multipliers need not satisfy complementarity. We use only uniform
strong convexity and add the two inequalities at $x$ and $x'$ to obtain
\begin{equation*}
 \mu\|x-x'\|^2\le
 \langle\Pi(\nu-\nu'),F(x')-F(x)\rangle \qquad(\mu>0).
\end{equation*}
For (iii), take $\Pi=\operatorname{diag}(\Pi_{\operatorname{ran}h'(\bar x)},I)$
and $\nu=(\bar y,W)$ with $(x,W)$ satisfying the premise of
\eqref{ob:compat}. Apply the Aubin estimate from $(\bar x,\bar\nu)$
at zero to obtain $(x',\nu')$ at $a$. Since
$\Pi_{\operatorname{ran}h'(\bar x)}h(x)=h(x')=0$, the right-hand side
reduces to $\langle W-W',g(x')-g(x)\rangle\le0$ by monotonicity
of $N_{\mathbb S^k_+}$. Hence $x=x'$ and $h(x)=0$.

For (i), by Lemma~\ref{ob:equations} it suffices to show that
$\Pi F(x)=0$ implies $F(x)=0$ for $\Pi=\Pi_{\operatorname{ran}F'(\bar x)}$.
Fix $W^-\prec0$ sufficiently close to the reference block and put
$\nu=(\bar y,W^-)$. Since $F'(\bar x)^*\Pi=F'(\bar x)^*$,
$(\bar x,\nu)$ solves the modified system at
$a^-=\nabla f(\bar x)+F'(\bar x)^*\nu$, which need not be zero.
Starting at this solution, the Aubin estimate and smoothness give
\[
 \|(x'-\bar x,\nu'-\nu)\|\le c\|a-a^-\|=O(\|x-\bar x\|).
\]
With $W^-$ fixed, we have $W'\prec0$ for $x$ sufficiently close
to $\bar x$. Thus $F(x')=0$ and the right-hand side of the strong
convexity estimate is $-\langle\nu-\nu',\Pi F(x)\rangle=0$.
Consequently $x=x'$ and $F(x)=0$. For $k=0$ omit the matrix block.
This proves (i) and completes the proof of (a).

\emph{Proof of (b).}
Suppose $S_{\rm opt}^\epsilon$ has the Aubin property. For each
small $a$ it gives an optimal triple within $c\|a\|$ of the reference
triple, hence in the starting neighborhood of the estimate.
Let $x_a$ be its primal component. For any other minimizer $z$ in
\eqref{eq:tilted}, apply the estimate from the triple at $a$ to
$a+t(z-x_a)$, $t>0$, obtaining $x_t\to x_a$. Optimality of $z$ at
$a$ and of $x_t$ at the new parameter gives
\[
 0\le f(x_t)-f(z)-\langle a,x_t-z\rangle
 \le t\langle z-x_a,x_t-z\rangle .
\]
Dividing by $t$ and letting $t\downarrow0$ gives $0\le-\|z-x_a\|^2$.
Thus $z=x_a$ even if $z$ has no multiplier. Comparing two arbitrary
small tilts by the Aubin estimate gives tilt stability.

Now suppose that $\bar x$ is tilt-stable. Since $m(a)\to\bar x$,
we can use a common smaller ball without changing $m$ or
$S_{\rm opt}^\epsilon$ locally. Adding the optimality inequalities
for two tilts shows that $m$ is monotone.
Thus $T_\rho(a)=a+\rho(m(a)-\bar x)$ is Lipschitz and strongly
monotone with constant one. Let $l$ be a Lipschitz constant for
$T_\rho$ on a small closed ball about zero. For $0<t<2/l^2$,
$a\mapsto a-t(T_\rho(a)-\xi)$ has Lipschitz constant at most
$\sqrt{1-2t+t^2l^2}<1$. Since $T_\rho(0)=0$, this contraction
maps the ball into itself for small $\xi$. Its fixed point solves
$T_\rho(a)=\xi$, and strong monotonicity gives a nonexpansive local inverse.

At $T_\rho(a)$ the regularized objective differs from that in
\eqref{eq:tilted} by $\rho\|x-m(a)\|^2/2$ and a constant.
Hence $m(a)$ is its unique minimizer on the same feasible ball.
Every nearby regularized KKT triple must have this primal component
by the first paragraph of the proof. Since the objective gradients
agree at $m(a)$, the multiplier sets coincide, even if empty.
Thus for a neighborhood $V$ of $(\bar x,\bar y,\overline{\Gamma})$,
\[
 S_\rho(T_\rho(a))\cap V=S_{\rm opt}^\epsilon(a)\cap V
 \quad\text{for all small }a .
\]
Starting in a smaller neighborhood, either Aubin estimate gives a
triple in $V$ for all sufficiently small parameter changes. Since
$T_\rho$ and its local inverse are Lipschitz, the two Aubin properties
are equivalent. Part (a) now gives (b).
\end{proof}

\subsection{Noncriticality and semi-isolated calmness}\label{sec:equiv}
The preceding results compare two tilts with the constraints fixed.
Under canonical perturbations we compare each solution with
$\{\bar x\}\times\mathcal M(\bar x)$. In fact, \eqref{eq:calm-KKT2}
holds if and only if there exist $c_f,c_x>0$ such that
\begin{align}
 \dist((y,\Gamma),\mathcal M(\bar x))&\le c_f\|(a,b)\|
   &&\text{for } (y,\Gamma)\in M_{\bar x}(a,b),\tag{F}\label{stab:frozen}\\
 \|x-\bar x\|&\le c_x\|\delta\|
   &&\text{for } (x,y,\Gamma)\in S(\delta),\tag{\ensuremath{E_x}}\label{stab:primal}
\end{align}
locally at $((0,0),(\bar y,\overline{\Gamma}))$ and
$(0,(\bar x,\bar y,\overline{\Gamma}))$, respectively.
Necessity follows by fixing $x=\bar x$ or retaining the primal term.
Conversely, given $(x,y,\Gamma)\in S(\delta)$ near the reference
triple, put $a'=\nabla_xL(\bar x,y,\Gamma)$ and $b'=G(\bar x)-G(x)+b$.
Then $(y,\Gamma)\in M_{\bar x}(a',b')$ and $(a',b')=O(\|\delta\|)$
by \eqref{stab:primal} and smoothness. Hence \eqref{stab:frozen}
applies. See \cite[Theorem~3.2 of the preprint]{LPstrong} and
\cite[Lemma~3.2 and Corollary~4.6]{BM2026} for related results.

To relate \eqref{stab:frozen} to the closedness condition of
Mordukhovich and Sarabi~\cite[(5.19)]{MSarabiV4}, put
\[
 \mathcal P=\mathbb R^e\times\mathcal C_K^\circ,\qquad
 \mathcal D=\{(v,V)\in\mathcal P:h'(\bar x)^*v+G'(\bar x)^*V=0\}.
\]
Their condition reads
\begin{equation*}
 \mathcal P-\mathcal D\ \text{is closed}. \tag{C}\label{stab:closed}
\end{equation*}
\begin{remark}\label{rem:bridge}
Condition~\eqref{split:weak} implies both calmness \eqref{stab:frozen}
of $M_{\bar x}$ and \eqref{stab:closed}. Indeed,
$V\in\mathcal C_K^\circ$ means $G(\bar x)V=0$ and
$P_\beta^\top VP_\beta\preceq0$. If a strictly complementary
multiplier exists, its difference from the reference multiplier lies
in $\mathcal D$. The matrix component of this difference is negative
definite on the common kernel whenever it is nontrivial.
Adding a large multiple of the difference to any element of
$\operatorname{span}\mathcal P$ puts it in $\mathcal P$, so
$\mathcal P-\mathcal D=\operatorname{span}\mathcal P$.
The affine stationarity set meets the relative interior of
$\mathbb R^e\times N_K(G(\bar x))$. By bounded linear regularity
\cite[Proposition~2.3]{CSToh2016} it suffices to estimate the distances
to these sets. For nearby $(y,\Gamma)\in M_{\bar x}(a,b)$, the first
distance is $O(\|a\|)$ by the pseudoinverse formula.
For the second, let $\Pi=\Pi_{\ker G(\bar x)}$. Then
$\Pi\Gamma\Pi\in N_K(G(\bar x))$ and $(G(\bar x)-b)\Gamma=0$ gives
$\|\Gamma-\Pi\Gamma\Pi\|_F\le2\|(I-\Pi)\Gamma\|_F
=2\|G(\bar x)^\dagger b\Gamma\|_F=O(\|b\|_F)$.
If no multiplier is strictly complementary, \eqref{ob:vert} gives
$\mathcal D=\ker h'(\bar x)^*\times\{0\}$ and
$\mathcal P-\mathcal D=\mathcal P$. Restrict $M_{\bar x}$ to
$y-\bar y\in\operatorname{ran}h'(\bar x)$. At the reference point
any tangent to this graph with zero parameter component has multiplier
component in $\mathcal D\cap(\operatorname{ran}h'(\bar x)\times\mathbb S^n)=\{0\}$.
Thus the restriction is isolatedly calm \cite[Corollary~4E.2]{DoRo14}.
Projecting $y-\bar y$ onto $\operatorname{ran}h'(\bar x)$ preserves
stationarity. By Corollary~\ref{ob:vertcor}, the distance of the
projected pair to $(\bar y,\overline{\Gamma})$ is precisely
$\dist((y,\Gamma),\mathcal M(\bar x))$, proving \eqref{stab:frozen}.
\end{remark}

Under \eqref{split:weak} it remains to verify \eqref{stab:primal}.
Consider the homogeneous linearized KKT system
\begin{equation}\label{split:tangent}
 \begin{aligned}
 &\nabla^2_{xx}L(\bar x,\bar y,\overline{\Gamma})u
      +h'(\bar x)^*v+G'(\bar x)^*V=0,\\
 &h'(\bar x)u=0,\qquad
 (G'(\bar x)u,V)\in T_{\Omega^n}(G(\bar x),\overline{\Gamma}).
 \end{aligned}
\end{equation}
The multiplier $(\bar y,\overline{\Gamma})$ is \emph{noncritical}
if every solution $(u,v,V)$ of \eqref{split:tangent} has $u=0$
\cite[Definition~3.1]{MSarabiV4}. The multiplier directions may be nonzero.

\begin{corollary}\label{split:semi-all}
For the canonical mapping \eqref{eq:KKT-NLSDP-p}, semi-isolated calmness
at $(0,(\bar x,\bar y,\overline{\Gamma}))$ implies noncriticality of
$(\bar y,\overline{\Gamma})$. Under \eqref{split:weak}, in particular
under \eqref{ob:EB}, the converse holds.
\end{corollary}
\begin{proof}
Apply \cite[Theorem~5.6]{MSarabiV4} with mapping $(h,G)$, set
$\{0\}\times K$ and perturbations $(a_1,(-a_2,-b))$.
The reduction $(r,X)\mapsto(r,q(X))$ has surjective derivative by
\eqref{ob:schur}. Remark~\ref{rem:bridge} supplies both hypotheses
for the converse. See also \cite[Corollary~4.14]{BM2026}.
\end{proof}

\section{Second-order conditions, quadratic growth, and KKT stability}
\label{sec:growth}
A tilt may move a multiplier outside $\mathcal M(\bar x)$. For the
fixed objective, we show that \eqref{ob:faces} at one maximum-rank
KKT block suffices to compute the growth modulus.

\subsection{A common choice of feasible points}\label{sec:realize}
Let $\bar x$ be a KKT point and $W=\overline{P}_{\bar\alpha}^\top
\Gamma\overline{P}_{\bar\alpha}$ for $\lambda=(y,\Gamma)\in\mathcal M(\bar x)$.
Since $\langle\nabla f(\bar x),d\rangle=-\langle W,g'(\bar x)d\rangle$
for $d\in\ker h'(\bar x)$, we have
\[
 \mathcal C_0=\{d:h'(\bar x)d=0,\ g'(\bar x)d\succeq0,\
                         \langle\nabla f(\bar x),d\rangle=0\}.
\]
In particular, $(g'(\bar x)d)W=0$ for every critical direction $d$
and every KKT block $W$. Choose a KKT block $W_*$ of maximum rank
and consider the error bound
\begin{equation}\label{eq:max-face}
 \dist(x,\mathcal F_{W_*})\le c\big(\|h(x)\|+
 \dist(g(x),\Pi_{\ker W_*}\mathbb S^k_+\Pi_{\ker W_*})\big)
 \quad (x\ \text{near }\bar x)
\end{equation}
for some $c>0$. By Proposition~\ref{prop:all-eb} and Theorem~\ref{ob:character},
\eqref{ob:EB} at any one KKT multiplier implies \eqref{eq:max-face}.

\begin{lemma}[Second-order correction]\label{lem:realize}
Suppose \eqref{eq:max-face} holds. For each $d\in\mathcal C_0$ and
every sufficiently small $t>0$ there exists $x_t\in\mathcal F$ such that
\begin{equation}\label{eq:realize}
 x_t=\bar x+td+O(t^2),\qquad
 g(x_t)W=0\quad\text{for all }(y,\Gamma)\in\mathcal M(\bar x).
\end{equation}
For each such multiplier, $\Gamma_t=\Psi(G(x_t),W)$ satisfies
$(x_t,\Gamma_t)\in\mathcal F_{\rm g}$ and
$\overline{P}_{\bar\alpha}^\top\Gamma_t\overline{P}_{\bar\alpha}=W$.
\end{lemma}
\begin{proof}
For every KKT block $W$, convexity of $\mathcal M(\bar x)$ gives
another such block $(W_*+W)/2$. Its kernel is $\ker W_*\cap\ker W$
by negative semidefiniteness. Maximality of the rank of $W_*$
therefore gives $\ker W_*\subseteq\ker W$ and
$\mathcal F_{W_*}\subseteq\mathcal F_W$.

Fix $d\in\mathcal C_0$ and set $z_t=\bar x+td$. Since $h(z_t)=O(t^2)$
and $g(z_t)=t g'(\bar x)d+O(t^2)$ with $t g'(\bar x)d$ in the face
exposed by $W_*$, \eqref{eq:max-face} gives $x_t\in\mathcal F_{W_*}$
within $O(t^2)$ of $z_t$. The same $x_t$ thus works for every $W$.
The assertions about $\Gamma_t$ follow from \eqref{ob:lift}. Only
its kernel block is fixed. Its off-diagonal blocks may vary to first order.
\end{proof}

For scalar inequalities, Andreani et al.\ \cite[Theorem~3.4]{ABHS17}
impose Abadie's condition after treating the inequalities in the
maximal positive support of a multiplier as equalities. See also
\cite[Proposition~4.4]{AHRS26} for a common feasible arc under the
reformulated McCormick condition.

\subsection{The second subderivative and the quadratic growth modulus}
Let $\delta_D$ denote the indicator function of $D$, equal to zero
on $D$ and $+\infty$ elsewhere. For $\varphi=f+\delta_{\mathcal F}$,
the second subderivative at $\bar x$ for $0$ is
\[
 d^2\varphi(\bar x\mid0)(d)
 =\liminf_{t\downarrow0,\,d'\to d}
 \frac{\varphi(\bar x+td')-\varphi(\bar x)}{t^2/2}.
\]
For each $\lambda=(y,\Gamma)\in\mathcal M(\bar x)$ the reduced
Lagrangian $\ell_\lambda=f+\langle y,h\rangle+\langle W,g\rangle$
satisfies $\nabla\ell_\lambda(\bar x)=0$ and $\ell_\lambda\le f$
on $\mathcal F$ near $\bar x$. Under \eqref{eq:max-face},
Lemma~\ref{lem:realize} gives equality at the same points for all
$\lambda$. Since the off-diagonal blocks in \eqref{ob:schur} vanish
at $G(\bar x)$, differentiating each once gives
\[
 q''(G(\bar x))[U,U]=-2\overline{P}_{\bar\alpha}^\top
 UG(\bar x)^\dagger U\overline{P}_{\bar\alpha}\qquad(U\in\mathbb S^n).
\]
Thus, with $G(\bar x)^\dagger$ denoting the Moore--Penrose inverse,
\begin{equation}\label{eq:curvature}
 \begin{aligned}
 Q_\lambda(d)&:=\langle d,\nabla^2\ell_\lambda(\bar x)d\rangle\\
 &=\langle d,\nabla^2_{xx}L(\bar x,y,\Gamma)d\rangle
 -2\langle\Gamma,(G'(\bar x)d)G(\bar x)^\dagger(G'(\bar x)d)\rangle .
 \end{aligned}
\end{equation}

\Needspace{10\baselineskip}
\begin{theorem}[Second-order formulas independent of the multiplier]\label{thm:d2}
Let $\bar x$ be a KKT point. Suppose \eqref{eq:max-face} holds for
a KKT block of maximum rank, as is the case under \eqref{ob:EB} at
one multiplier. Then for every $\lambda\in\mathcal M(\bar x)$,
\begin{align}
 d^2\varphi(\bar x\mid0)(d)&=Q_\lambda(d)+\delta_{\mathcal C_0}(d)
 \quad(d\in\mathcal X),\label{eq:d2}\\
 \liminf_{\substack{x\to\bar x,\ x\in\mathcal F\\x\ne\bar x}}
 \frac{2(f(x)-f(\bar x))}{\|x-\bar x\|^2}
 &=\min_{\substack{d\in\mathcal C_0\\\|d\|=1}}Q_\lambda(d).
 \label{eq:modulus}
\end{align}
The left side of \eqref{eq:modulus} is the quadratic growth modulus,
with the minimum over the empty set taken as $+\infty$. Moreover,
$\varphi$ is twice epi-differentiable and parabolically regular at $\bar x$ for $0$.
\end{theorem}
\begin{proof}
Fix $\lambda\in\mathcal M(\bar x)$. Since $\varphi\ge\ell_\lambda$
locally with equality at $\bar x$, Taylor expansion gives
$d^2\varphi(\bar x\mid0)(d)\ge Q_\lambda(d)$. Any limit $d$ of feasible
difference quotients satisfies $h'(\bar x)d=0$ and $g'(\bar x)d\succeq0$.
If such a $d$ is outside $\mathcal C_0$, stationarity gives
$\langle\nabla f(\bar x),d\rangle=-\langle W,g'(\bar x)d\rangle>0$,
so the second difference quotients tend to $+\infty$.
The same conclusion holds if no feasible difference quotients approach $d$.

For $d\in\mathcal C_0$, the points in \eqref{eq:realize} satisfy
\[
 f(x_t)-f(\bar x)=\ell_\lambda(x_t)-\ell_\lambda(\bar x)
 =\tfrac12 t^2 Q_\lambda(d)+o(t^2).
\]
Thus $d_t=(x_t-\bar x)/t$ attains the lower limit along every
prescribed sequence $t\downarrow0$, proving \eqref{eq:d2} and
twice epi-differentiability. Since $d_t=d+O(t)$, we also obtain
parabolic regularity \cite[Definition~3.1 of the preprint]{MSepi}.

For unit $d\in\mathcal C_0$ the same points give the upper bound in
\eqref{eq:modulus} since $\|x_t-\bar x\|/t\to1$. Conversely, normalize
feasible displacements realizing the lower limit, take a subsequence
converging to a unit direction and apply \eqref{eq:d2}. If $\bar x$
is isolated in $\mathcal F$, \eqref{eq:realize} rules out unit critical directions.
\end{proof}

Under MSCQ the maximizing multiplier in \cite[Theorems~5.6 and~6.2]{MMS}
may depend on $d$. The proof under Strong-CRSC
\cite[Theorem~2 and Proposition~3]{AHMR} chooses a face for each $d$.
Here one face suffices for all directions even when both qualifications
fail (Example~\ref{ex:crsc}).

\subsection{Noncriticality and quadratic growth}
To compare noncriticality at different multipliers, we first
eliminate the multiplier directions in \eqref{split:tangent}.
For the corresponding quadratic program in nonlinear programming,
see the discussion following (11) in \cite{IKS}.

\begin{lemma}\label{lem:vi}
Suppose \eqref{split:weak} holds at $\lambda=(y,\Gamma)\in\mathcal M(\bar x)$.
Then the primal components of solutions of \eqref{split:tangent}
at $\lambda$ are precisely the solutions of
\begin{equation}\label{eq:vi}
 0\in\nabla^2\ell_\lambda(\bar x)d+N_{\mathcal C_0}(d).
\end{equation}
\end{lemma}
\begin{proof}
Let $F=\Pi_{\ker W}\mathbb S^k_+\Pi_{\ker W}$ and take normals in
$\mathbb S^k$. By Proposition~\ref{prop:T_Omega-formula},
$(G'(\bar x)d,V)\in T_{\Omega^n}(G(\bar x),\Gamma)$ if and only if
$g'(\bar x)d\in F$ and
\[
 \begin{aligned}
 V={}&-G(\bar x)^\dagger(G'(\bar x)d)\Gamma
       -\Gamma(G'(\bar x)d)G(\bar x)^\dagger
       +\overline{P}_{\bar\alpha}Z\overline{P}_{\bar\alpha}^\top,\\
 & Z\in N_F(g'(\bar x)d).
 \end{aligned}
\]
Indeed, the linearized product determines the blocks outside
$\ker G(\bar x)$. The remaining conditions are
$\Pi_{\ker W}Z\Pi_{\ker W}\preceq0$ and $\langle Z,g'(\bar x)d\rangle=0$.
By polarization of \eqref{eq:curvature}, applying $G'(\bar x)^*$
to the first two terms of $V$ gives the curvature contribution to
$\nabla^2\ell_\lambda(\bar x)d$.

To recover $v$ and $Z$ from \eqref{eq:vi}, we need the normal cone
to $\mathcal C_0$. The cone
\[
 (h,g)'(\bar x)^*(\mathbb R^e\times F^\circ),\qquad
 F^\circ=\{Z\in\mathbb S^k:\Pi_{\ker W}Z\Pi_{\ker W}\preceq0\},
\]
has polar $\{d:h'(\bar x)d=0,\ g'(\bar x)d\in F\}=\mathcal C_0$.
We show that this image is closed under \eqref{split:weak}.

If a strictly complementary multiplier with components $y^s,W^s$
in the reduced coordinates exists, $(y^s-y,W^s-W)\in\ker(h,g)'(\bar x)^*$.
Since $W^s\prec0$ for $k>0$, adding a large multiple of this pair
moves any $(v,Z)$ into $\mathbb R^e\times F^\circ$ without changing
its image. Thus the image is the whole range of $(h,g)'(\bar x)^*$.

Otherwise, restrict $v$ to $\operatorname{ran}h'(\bar x)$ by projection,
leaving $h'(\bar x)^*v$ unchanged. If $(v,Z)$ in the restricted cone
has zero image, then $V=\overline{P}_{\bar\alpha}Z\overline{P}_{\bar\alpha}^\top$
satisfies $(0,V)\in T_{\Omega^n}(G(\bar x),\Gamma)$ and
$h'(\bar x)^*v+G'(\bar x)^*V=0$. By Corollary~\ref{ob:vertcor},
$V=0$ and $h'(\bar x)^*v=0$, whence $Z=0$ and $v=0$.
Consequently any sequence in this closed cone with convergent
images is bounded. Otherwise normalization would give a unit element
with zero image. Taking a convergent subsequence proves closedness.

By the bipolar theorem the image equals $\mathcal C_0^\circ$.
Intersecting with $d^\perp$ for $d\in\mathcal C_0$ gives
\[
 N_{\mathcal C_0}(d)=\operatorname{ran}h'(\bar x)^*
                +g'(\bar x)^*N_F(g'(\bar x)d),
\]
since $\langle h'(\bar x)^*v+g'(\bar x)^*Z,d\rangle
=\langle Z,g'(\bar x)d\rangle$. Substitution gives \eqref{eq:vi}.
Conversely, this normal cone formula supplies $v,Z$ for each solution
of \eqref{eq:vi}, and the displayed expression for $V$ recovers a
solution of \eqref{split:tangent}.
\end{proof}

The second-order sufficient condition (SOSC) at $\lambda$ is
\begin{equation}\label{frz:sosc}
 Q_\lambda(d)>0\qquad(0\ne d\in\mathcal C_0).
\end{equation}
Theorem~\ref{thm:d2} relates SOSC to quadratic growth.
To deduce SOSC from noncriticality at a local minimizer we also
need the converse construction in Lemma~\ref{lem:vi}. The joint
bound supplies both \eqref{eq:max-face} and \eqref{split:weak}.

\Needspace{13\baselineskip}
\begin{theorem}[Quadratic growth and noncritical multipliers]\label{thm:growth}
Suppose \eqref{ob:EB} holds at one KKT multiplier. The following
statements are equivalent.
\begin{itemize}
\item[(i)] Some multiplier is noncritical.
\item[(ii)] Every multiplier is noncritical.
\item[(iii)] The estimate \eqref{eq:calm-KKT2} holds at some multiplier.
\item[(iv)] The estimate \eqref{eq:calm-KKT2} holds at every multiplier.
\end{itemize}
If $\bar x$ is a local minimizer, they are also equivalent to each of
the following statements.
\begin{itemize}
\item[(v)] Quadratic growth holds at $\bar x$.
\item[(vi)] SOSC holds at some multiplier.
\item[(vii)] SOSC holds at every multiplier.
\end{itemize}
The multipliers range over $\mathcal M(\bar x)$. The neighborhoods and
constants may depend on the multiplier.
\end{theorem}
\begin{proof}
By Proposition~\ref{prop:all-eb}, \eqref{ob:EB} and hence
\eqref{split:weak} hold at every multiplier. Let $d,e\in\mathcal C_0$.
Since $d+t(e-d)\in\mathcal C_0$ for $0\le t\le1$, \eqref{eq:d2} shows
that $Q_\lambda(d+t(e-d))$ is independent of $\lambda$.
Differentiating at $t=0$ from the right gives the same conclusion
for $\langle\nabla^2\ell_\lambda(\bar x)d,e-d\rangle$.
By \eqref{eq:vi}, $d$ solves the inclusion if and only if this
quantity is nonnegative for all $e\in\mathcal C_0$.
Thus Lemma~\ref{lem:vi} gives (i)$\Leftrightarrow$(ii), and
Corollary~\ref{split:semi-all} gives the equivalences with (iii) and (iv).

By \eqref{eq:modulus} and compactness of the unit section of $\mathcal C_0$,
(v)--(vii) are equivalent. Pairing \eqref{eq:vi} with $d$ gives
$Q_\lambda(d)=0$, so (vi) implies (i). Conversely, suppose that
$\bar x$ is a local minimizer and $\lambda$ is noncritical.
By \eqref{eq:d2}, $Q_\lambda\ge0$ on $\mathcal C_0$. If SOSC fails at
$\lambda$, a nonzero $d$ minimizes $Q_\lambda/2$ on $\mathcal C_0$
with value zero. Its first-order necessary condition is \eqref{eq:vi},
contradicting noncriticality by Lemma~\ref{lem:vi}.
\end{proof}

Thus \eqref{eq:max-face} at a maximum-rank KKT block together with
\eqref{split:weak} at one multiplier can replace \eqref{ob:EB}, by
Proposition~\ref{prop:all-eb}. Only the implication from noncriticality
to SOSC uses local minimality.

SOSC implies noncriticality \cite[Proposition~3.9]{MSarabiV4} and,
together with \eqref{stab:frozen}, gives \eqref{eq:calm-KKT2}
\cite[Theorem~5.9]{MSarabiV4}. See also \cite[Theorem~3 of the preprint]{WD2024}
when a strictly complementary multiplier exists.
The minimization argument in
\cite[Theorem~4.2, (iv)$\Rightarrow$(ii) of the preprint]{MMSsqp}
uses multiplier uniqueness and calmness at the fixed primal point.
Here Lemma~\ref{lem:vi} recovers the multiplier directions also in
the nonunique case.

The estimate \eqref{eq:calm-KKT2} in Theorem~\ref{thm:growth}
also gives a bound in terms of the KKT residual at a trial triple.

\begin{corollary}[KKT residual bound]\label{cor:residual}
Suppose \eqref{ob:EB} holds at one KKT multiplier and quadratic growth
holds at $\bar x$. For each compact $M'\subseteq\mathcal M(\bar x)$,
there exists $c>0$ such that near $\{\bar x\}\times M'$,
\begin{equation}\label{eq:natural}
 \begin{aligned}
 &\|x-\bar x\|+\dist((y,\Gamma),\mathcal M(\bar x))\\
 &\quad\le c\big(\|\nabla_xL(x,y,\Gamma)\|+\|h(x)\|
      +\|G(x)-\Pi_K(G(x)+\Gamma)\|_F\big).
 \end{aligned}
\end{equation}
\end{corollary}
\begin{proof}
Set $b=G(x)-\Pi_K(G(x)+\Gamma)$ and $\Gamma'=\Gamma+b$.
Then $(x,y,\Gamma')\in S(\nabla_xL(x,y,\Gamma'),h(x),b)$.
Since the change in stationarity is $G'(x)^*b$, local boundedness
of $G'$ and the triangle inequality give \eqref{eq:natural} from
Theorem~\ref{thm:growth} near each reference triple.
A finite subcover gives a common constant.
\end{proof}

We conclude this section by comparing the roles of quadratic growth
and tilt stability under \eqref{ob:EB}. In case (I) of Theorem~\ref{ob:class},
$\mathcal C_0=\ker h'(\bar x)\cap\ker g'(\bar x)$. In case (III),
take $d_0\in\ker h'(\bar x)$ with $g'(\bar x)d_0=R_0$. Then
$\mathcal C_0=(\ker h'(\bar x)\cap\ker g'(\bar x))+\mathbb R_+d_0$
by \eqref{split:critical-image}. In both cases
$\mathcal C_0\cup(-\mathcal C_0)=\operatorname{span}\mathcal C_0$,
so positivity extends to the span by evenness.

In case (II), $g'(\bar x)$ maps $\mathcal C_0$ onto the face exposed
by $W$, and this extension may fail. Consider minimizing
$(\operatorname{tr}X)^2/2$ over $X\succeq0$ for $n\ge2$.
At zero the identity constraint mapping gives \eqref{ob:EB},
the unique multiplier is zero and $\mathcal C_0=\mathbb S^n_+$.
Here $Q_0(H)=(\operatorname{tr}H)^2\ge\|H\|_F^2$ on $\mathcal C_0$
but vanishes on traceless matrices. Thus SOSC holds while the strong
SOSC in \cite[Definition~2.2 of the preprint]{WDZZ} fails.
For the tilt $tI_n$, $t>0$, every positive semidefinite matrix of
trace $t$ minimizes $(\operatorname{tr}X-t)^2/2-t^2/2$.
Hence quadratic growth in Theorem~\ref{thm:growth} cannot replace
tilt stability in Theorem~\ref{thm:tilt}.

\section{Examples}\label{sec:examples}
We now examine which conclusions of Theorem~\ref{thm:growth} can fail
in the absence of \eqref{ob:EB}. Throughout this section $\bar x=0$
and there are no equalities. We write $Q_\Gamma$ for \eqref{eq:curvature}
and $a=a_1$ in \eqref{eq:KKT-NLSDP-p}.

\subsection{Dependence of noncriticality on the multiplier}\label{sec:converses}
For $G_0,G_1$ in \eqref{eq:two} and $G_2(x)=\operatorname{diag}(x_1^3,x_1+x_2^2)$
with the same objective, $\mathcal C_0=\{(0,v):v\in\mathbb R\}$,
$d^2\varphi(0\mid0)(0,v)=v^2$ and the growth modulus is one.
Each problem admits a strictly complementary multiplier,
$-I_2/2$ for $G_0,G_1$ and $-I_2$ for $G_2$.
Thus noncriticality is equivalent to \eqref{eq:calm-KKT2} at each
multiplier by Corollary~\ref{split:semi-all}.

For $G_0$ the joint bound holds by Example~\ref{ex:kkt-split-background}.
Thus every multiplier gives the exact modulus and is noncritical.
For $G_1$ put $\theta=-\Gamma_{22}$. Since $\Gamma\preceq0$ and
$\operatorname{tr}\Gamma=-1$, $\theta$ ranges over $[0,1]$.
The term $\Gamma_{22}x_2^2$ in the Lagrangian gives
$Q_\Gamma(0,v)=(1-2\theta)v^2$. Only $\Gamma=-E_{11}$ gives the
exact modulus since $\theta=0$ forces $\Gamma_{12}=0$.
The rank in \eqref{eq:max-face} matters. For $W=-E_{11}$,
$\mathcal F_W=\{x_1=0\}$ and
$\dist(x,\mathcal F_W)=|x_1|\le\dist(G_1(x),\mathbb R_+E_{22})$.
For $W=-I_2/2$ the face is $\{0\}$ and the estimate fails along $(0,t)$.

Here SOSC holds exactly for $\theta<1/2$. In \eqref{split:tangent},
complementarity gives $u_1\Gamma=0$, hence $u_1=0$. The second
component of stationarity gives $(1-2\theta)u_2=0$. If $\theta=1/2$,
any $(0,u_2)$ with zero multiplier direction solves the system.
Thus noncriticality holds exactly for $\theta\ne1/2$.
At $\overline{\Gamma}=-I_2/2$, the perturbation $a=0$, $b=t^2E_{22}$
gives the KKT pair $((0,t),\overline{\Gamma})$, violating
\eqref{stab:primal} since $|t|/\|b\|_F=1/|t|\to\infty$.

For $G_2$, stationarity gives $\Gamma_{22}=-1$ and
$Q_\Gamma(0,v)=-v^2$ for every multiplier. All are noncritical,
since $(G_2'(0)u)\Gamma=0$ in \eqref{split:tangent} forces $u_1=0$
and linearized stationarity gives $-u_2=0$.
Here $G_2^{-1}(0)=\{0\}$ and $\|G_2(0,t)\|_F=t^2$, so
\eqref{ob:zero} and \eqref{ob:EB} fail. For $a=(0,t)$, $t\ne0$,
the minimizer $(0,t)$ admits no multiplier. Complementarity forces
$\Gamma_{22}=0$, whereas stationarity in $x_1$ requires $\Gamma_{22}=-1$.

Even for $G_0$ the perturbation class matters. For a small tilt
$a=(p,q)$ the minimizer is $(0,q)$ and the multipliers are the
negative semidefinite matrices of trace $p-1$. Scaling by
$(1-p')/(1-p)$ gives a multiplier for $a'=(p',q')$ within $|p-p'|$
since $\|\Gamma\|_F\le1-p$. This gives the Aubin property for the
optimal pairs. When $b$ varies, complementarity near $-I_2/2$
requires $x_1I_2=b$. Arbitrarily small nonscalar $b$ preclude
nearby KKT pairs.

\subsection{Primal constraint qualifications and multiplier stability}
\begin{example}[The joint bound versus MSCQ and Strong-CRSC]\label{ex:crsc}
We first give an NLSDP satisfying \eqref{ob:EB} without either
primal qualification. For $x=(s,t)$, take $f(x)=s+\|x\|^2/2$ and
\[
 G(x)=\begin{bmatrix}
 1&t&0&0\\ t&s+t^2&0&0\\0&0&s(1+t)&0\\0&0&0&-s^2
 \end{bmatrix},\qquad g(x)=\operatorname{diag}(s,s(1+t),-s^2).
\]
Here $\mathcal F=\mathcal Z=\{s=0\}$ by the last entry.
For $s>0$, $\dist((s,0),\mathcal F)=s$ and $\dist(G(s,0),K)=s^2$,
so MSCQ fails. The tangent cone $\{(0,v):v\in\mathbb R\}$ is
strictly smaller than the linearized cone $\{(u,v):u\ge0\}$,
ruling out Strong-CRSC by \cite[Theorem~1 and Definition~5]{AHMR}.
Stationarity gives
\[
 \mathcal M(0)=\{\operatorname{diag}(0,W):W\in\mathbb S^3_-,\
                                    W_{11}+W_{22}=-1\}.
\]
Since $W=\operatorname{diag}(-1/2,-1/2,-1)$ gives strict complementarity
and $\dist(x,\mathcal Z)=|s|\le\|g(x)\|_F$, Proposition~\ref{ob:separation}
and Corollary~\ref{ob:bycase}(I) give \eqref{ob:EB} at every multiplier.
For $d=(0,v)\in\mathcal C_0$ the Hessian and curvature terms
$(1+2W_{11})v^2$ and $-2W_{11}v^2$ sum to $v^2$, giving the exact
modulus one. The unique minimizer for a small tilt $a=(p,q)$ is
$(0,q)$. Hence Theorem~\ref{thm:tilt} gives the Aubin property of
the optimal pairs at every multiplier.
Conversely, minimize $\|x\|^2/2$ subject to
$G(s,t)=\operatorname{diag}(s,t)\succeq0$. At zero MSCQ holds with
constant one. Strong-CRSC holds since the derivative is constant and
the adjoint image of the normal cone is the closed negative orthant.
The unique multiplier is zero. Both $I_2$ and $E_{11}$ belong to
$\mathcal R$. Taking $R=I_2$ verifies \eqref{split:weak}, but for
$R=E_{11}$ the sum in \eqref{ob:rank} contains only diagonal matrices.
Thus \eqref{ob:EB} fails. For $\Gamma\in M_0(a,b)$,
$(\Gamma_{11},\Gamma_{22})=a$ and
$\|\Gamma\|_F\le-\operatorname{tr}\Gamma\le\sqrt2\|a\|$, proving
\eqref{stab:frozen}. To see why the comparison between two tilts fails,
take $\tau>0$ and set
\[
 a=(-\tau,-\tau^3),\qquad a'=(-\tau,0),\qquad
 \Gamma_\tau=-\begin{bmatrix}\tau&\tau^2\\\tau^2&\tau^3\end{bmatrix}.
\]
We have $\Gamma_\tau\in M_0(a,0)$ and $M_0(a',0)=\{-\tau E_{11}\}$.
The off-diagonal entries give $\dist(\Gamma_\tau,M_0(a',0))\ge\sqrt2\,\tau^2$
while $\|a-a'\|=\tau^3$. Thus the relative Aubin property fails
as predicted by Proposition~\ref{prop:relative}. The tilted minimizer
$\Pi_{\mathbb R^2_+}(a)$ depends Lipschitz continuously on $a$ and
equals zero for both tilts. Hence the optimal pairs also fail
to have the Aubin property.
\end{example}

\subsection{Stationarity and the distance to the multiplier set}
\begin{example}[Quadratic growth without semi-isolated calmness]\label{ex:ob-failure}
The estimate \eqref{ob:faces} may hold uniformly over all KKT blocks
while both \eqref{stab:frozen} and \eqref{stab:primal} fail.
For $x=(s,t)$ and $\ell=t+s^2$ consider
\[
 \min_x\ \ell+\tfrac12\|x\|^2\qquad\text{subject to}\qquad
 G(x)=\operatorname{diag}(s,\ell,\ell)\succeq0.
\]
Robinson CQ holds since $G'(0)(1,1)=I_3$. Stationarity gives
$\Gamma_{11}=0$ and $\Gamma_{22}+\Gamma_{33}=-1$, whence
$\mathcal M(0)=\{\operatorname{diag}(0,Z):Z\in\mathbb S^2_-,\
\operatorname{tr} Z=-1\}$. For each multiplier,
$L(x,\Gamma)=\|x\|^2/2\le f(x)$ on $\mathcal F$ with equality at
$x_s=(s,-s^2)$ for $s>0$. On $\mathcal C_0=\mathbb R_+\times\{0\}$
we have $Q_\Gamma(d)=\|d\|^2$. Thus every multiplier gives the exact
modulus one and satisfies SOSC.
For $W\preceq0$, let $r_W(x)=\dist(G(x),\Pi_{\ker W}\mathbb S^3_+\Pi_{\ker W})$.
If $W\in\mathcal M(0)$, then $\mathcal F_W=\{s\ge0,\ \ell=0\}$.
Testing on a unit vector in $\operatorname{ran}W\subseteq e_1^\perp$
and on $e_1$ gives $r_W(x)\ge\max\{|\ell|,-s\}$.
For $|s|\le1$, comparison with $(s_+,-s_+^2)$, $s_+=\max\{s,0\}$,
gives $\dist(x,\mathcal F_W)\le|s-s_+|+|\ell|+|s^2-s_+^2|\le3r_W(x)$.
Now perturb $\overline{\Gamma}=\operatorname{diag}(0,-1/2,-1/2)$ to
\[
 \Gamma_\tau=-\tfrac12(2\tau e_1-e_2)(2\tau e_1-e_2)^\top
              -\tfrac12e_3e_3^\top,\qquad \tau>0.
\]
Since $G(x)\Gamma_\tau=0$ forces $s=\ell=0$, we have
$\mathcal F_{\Gamma_\tau}=\{0\}$. Yet $u_\tau=e_1+2\tau e_2$
lies in $\ker\Gamma_\tau$. Comparing $G(x_s)=sE_{11}$ with
$su_\tau u_\tau^\top$ gives
\[
 \dist(x_s,\mathcal F_{\Gamma_\tau})\ge s,\qquad
 r_{\Gamma_\tau}(x_s)\le 2s\tau\sqrt{2+4\tau^2}.
\]
As $s>0$ can be arbitrarily small, any local constant for this
block is at least $1/(2\tau\sqrt{2+4\tau^2})$. Thus \eqref{ob:faces}
and hence \eqref{ob:EB} fail.
For a small tilt $a=(p,q)$, comparison with zero gives
$\|x\|\le2\|a\|$ at any minimizer. The derivative in $t$ is
$1+t-q>0$ near zero, so minimizing first in $t$ gives $t=-s^2$.
The remaining objective on $s\ge0$ is $(1/2+q)s^2+s^4/2-ps$.
Its minimizer solves $0\in(1+2q)s+2s^3-p+N_{\mathbb R_+}(s)$
and is Lipschitz in $(p,q)$ by uniform strong monotonicity and
local boundedness. Thus the origin is tilt-stable.
For $a=(-2\tau^2,0)$ the minimizer remains zero and
$\Gamma_\tau\in M_0(a,0)$. Yet
$\dist(\Gamma_\tau,\mathcal M(0))\ge\sqrt2\,\tau$ by the first row
and column. Hence \eqref{stab:frozen} and \eqref{eq:calm-KKT2}
fail at $\overline{\Gamma}$, although $\overline{\Gamma}$ is
noncritical by \cite[Proposition~3.9]{MSarabiV4}.
Here $\mathcal P=\{V:V_{11}\le0\}$ and $V_{11}=0$ for all
$V\in\mathcal D$, so \eqref{stab:closed} holds.
Allowing $b$ to vary also violates \eqref{stab:primal}. Take
$s=2\tau^2$, $b=s(E_{11}-u_\tau u_\tau^\top)$ and $a=(0,-s^2)$.
Then $G(x_s)-b=su_\tau u_\tau^\top$ is complementary to $\Gamma_\tau$
and $\nabla_x L(x_s,\Gamma_\tau)=(s-2\tau^2,-s^2)=a$.
Yet $\|x_s\|\ge2\tau^2$ while $\|(a,b)\|=O(\tau^3)$.
\end{example}

\begin{example}[Closedness at two different multipliers]\label{ex:estimate-only}
Even when \eqref{stab:frozen} holds at all multipliers, \eqref{stab:closed}
may depend on the multiplier. For $x=(t,s,u)\in\mathbb R\times
\mathbb R\times\mathbb R^2$, consider
\[
 \min_x\ 2t+\tfrac12\|x\|^2\qquad\text{subject to}\qquad
 G(x)=\begin{bmatrix}tI_2&u\\u^\top&s\end{bmatrix}\succeq0 .
\]
Since $G(1,1,0)=I_3$ and $t\ge0$ on $\mathcal F$, Robinson CQ holds
and the origin is the unique minimizer.
For $\Gamma=\left[\begin{smallmatrix}Z&v\\v^\top&w\end{smallmatrix}\right]$
we have $G^*\Gamma=(\operatorname{tr}Z,w,2v)$. Thus stationarity
determines the cross block $v$ and
$\mathcal M(0)=\{\operatorname{diag}(Z,0):Z\preceq0,\ \operatorname{tr}Z=-2\}$.
For $\Gamma\in M_0(a,b)$ near this set, put
$Z^*=-2Z/\operatorname{tr}Z$. Then $\operatorname{diag}(Z^*,0)\in\mathcal M(0)$.
Since $\|Z\|_F\le-\operatorname{tr}Z$,
\[
 \|\Gamma-\operatorname{diag}(Z^*,0)\|_F^2
 \le(\operatorname{tr}Z+2)^2+w^2+2\|v\|^2\le\|a\|^2 .
\]
Thus \eqref{stab:frozen} holds. Since $\nabla^2_{xx}L=I$ and $G(0)=0$,
SOSC holds at every multiplier. Together with \eqref{stab:frozen},
it implies \eqref{eq:calm-KKT2} by \cite[Theorem~5.9]{MSarabiV4}.
For every multiplier, $\mathcal R=\mathbb R_+E_{33}$, since
$G(x)\succeq0$ and $G(x)\Gamma=0$ force $t=0$ and then $u=0$.
Hence \eqref{split:weak} fails as $E_{33}\in\operatorname{ran}G\ne\mathbb S^3$.
\emph{(i)} At $\overline{\Gamma}^{(1)}=\operatorname{diag}(-1,-1,0)$
we have $\mathcal P=\{V:V_{33}\le0\}$ and $V_{33}=0$ for
$V\in\mathcal D$. Thus $\mathcal P-\mathcal D=\mathcal P$ is closed.
\emph{(ii)} At $\overline{\Gamma}^{(2)}=\operatorname{diag}(-2,0,0)$,
the trailing $2\times2$ block of $V\in\mathcal P$ is negative
semidefinite. If also $G^*V=0$, then $V_{33}=0$, so $V_{23}=0$
and the last row and column vanish. Set $U=e_2e_3^\top+e_3e_2^\top$.
For $\epsilon>0$,
\[
 D_\epsilon=\epsilon^{-1}(E_{11}-E_{22})\in\mathcal D,\qquad
 U-\epsilon E_{33}+D_\epsilon\in\mathcal P
\]
since the trailing block has determinant zero and negative trace.
For any $D\in\mathcal D$ the same block of $U+D$ has determinant
$-1$. Thus $U-\epsilon E_{33}\in\mathcal P-\mathcal D$ but
$U\notin\mathcal P-\mathcal D$, so \eqref{stab:closed} fails.
\end{example}

\section{Conclusion}\label{sec:conclusion}
In this paper, we have established necessary and sufficient conditions
for the joint error bound \eqref{ob:EB} in NLSDP. In particular,
the spanning condition \eqref{ob:rank} for all $0\ne R\in\mathcal R$
characterizes the relative Aubin property of $M_{\bar x}(\cdot,0)$.
Under objective tilts, the joint bound itself is equivalent to the
Aubin property of the KKT solution mapping after sufficiently strong
quadratic regularization.

For a fixed objective, the estimate on the face of the reduced cone
exposed by a maximum-rank KKT block yields a common feasible
correction for all multipliers in each critical direction. Thus
every multiplier gives the exact growth modulus. As
Example~\ref{ex:ob-failure} shows, even uniform estimates over all
KKT blocks need not imply semi-isolated calmness at a noncritical
multiplier.

\section*{Disclosure on AI Use}
AI-assisted tools were used for parts of literature comparisons, mathematical
derivations, checks of proofs and examples, and manuscript editing.
The authors assume responsibility for all content.

% \clearpage


\begin{thebibliography}{99}
\bibitem{ABHS17}
R.~Andreani, R.~Behling, G.~Haeser and P.~J.~S.~Silva,
On second-order optimality conditions in nonlinear optimization,
\emph{Optim. Methods Softw.} \textbf{32} (2017), no.~1, 22--38.
\href{https://doi.org/10.1080/10556788.2016.1188926}{doi:10.1080/10556788.2016.1188926}.
\href{https://www.ime.unicamp.br/~andreani/papers/abhs.pdf\#page=9}{Preprint, Theorem~3.4}.
\bibitem{AHRS26}
R.~Andreani, G.~Haeser, M.~da Rosa and T.~P.~Silveira,
Directional rank conditions and multiplier-independent second-order optimality
in nonlinear programming, preprint, \href{https://arxiv.org/abs/2612.11373v1}{arXiv:2612.11373v1}, 2026.
\bibitem{AHMR}
R.~Andreani, G.~Haeser, L.~M.~Mito and H.~Ram\'irez,
A minimal face constant rank constraint qualification for reducible conic programming,
\emph{Math. Program.} \textbf{215} (2026), 743--769.
\href{https://doi.org/10.1007/s10107-025-02237-w}{doi:10.1007/s10107-025-02237-w}.
\bibitem{Barvinok01}
A.~Barvinok, A remark on the rank of positive semidefinite matrices
subject to affine constraints, \emph{Discrete Comput. Geom.}
\textbf{25} (2001), 23--31. \href{https://doi.org/10.1007/s004540010074}{doi:10.1007/s004540010074}.
\bibitem{BI13}
R.~Behling and A.~Iusem, The effect of calmness on the solution set
of systems of nonlinear equations, \emph{Math. Program.}
\textbf{137} (2013), 155--165.
\href{https://webdoc.sub.gwdg.de/ebook/serien/e/IMPA_A/697.pdf}{Preprint}.
\bibitem{BM2026}
M.~Benko and P.~Mehlitz, On error bounds and noncritical Lagrange multipliers, preprint,
\href{https://arxiv.org/abs/2610.11491v2}{arXiv:2610.11491v2}, 2026.
\bibitem{CCSZ}
L.~Chen, R.~Chen, D.~Sun and L.~Zhang, Characterizations of the Aubin property
of the solution mapping for nonlinear semidefinite programming,
\emph{Math. Program.} \textbf{215} (2026), 637--668.
\bibitem{CSToh2016}
Y.~Cui, D.~Sun and K.-C.~Toh, On the asymptotic superlinear convergence of
the augmented Lagrangian method for semidefinite programming with multiple
solutions, \href{https://arxiv.org/abs/1610.00875}{arXiv:1610.00875}, 2016.
\bibitem{DSYe14}
C.~Ding, D.~Sun and J.~J.~Ye, First order optimality conditions for mathematical
programs with semidefinite cone complementarity constraints,
\emph{Math. Program.} \textbf{147} (2014), 539--579.
\bibitem{DoRo14}
A.~L.~Dontchev and R.~T.~Rockafellar, \emph{Implicit Functions and Solution
Mappings: A View from Variational Analysis}, 2nd ed., Springer, New York, 2014.
\bibitem{FIJ25}
A.~Fischer, A.~F.~Izmailov and M.~Jelitte, New sufficient and necessary
conditions for constrained and unconstrained Lipschitzian error bounds,
\emph{Optimization} \textbf{74} (2025), 4701--4731.
\href{https://doi.org/10.1080/02331934.2025.2547718}{doi:10.1080/02331934.2025.2547718}.
\bibitem{HJO}
R.~Henrion, A.~Jourani and J.~V.~Outrata, On the calmness of a class of
multifunctions, \emph{SIAM J. Optim.} \textbf{13} (2002), 603--618.
\bibitem{IKS}
A.~F.~Izmailov, A.~S.~Kurennoy and M.~V.~Solodov,
A note on upper Lipschitz stability, error bounds, and critical multipliers
for Lipschitz-continuous KKT systems, \emph{Math. Program.}
\textbf{142} (2013), 591--604.
\bibitem{KMO}
A.~Y.~Kruger, L.~Minchenko and J.~V.~Outrata,
On relaxing the Mangasarian--Fromovitz constraint qualification,
\emph{Positivity} \textbf{18} (2014), 171--189.
\bibitem{LPstrong}
Y.~Liu and S.~Pan, Strong calmness of perturbed KKT system for a class of
conic programming with degenerate solutions, \emph{Optimization}
\textbf{68} (2019), 1131--1156.
\href{https://arxiv.org/abs/1802.01277}{Preprint}.
\bibitem{MLYY}
K.~Meng, M.~Li, W.~Yao and X.~Yang,
Lipschitz-like property relative to a set and the generalized Mordukhovich criterion,
\emph{Math. Program.} \textbf{189} (2021), 455--489.
\href{https://arxiv.org/abs/2009.10536v1}{Preprint}.
\bibitem{MMS}
A.~Mohammadi, B.~S.~Mordukhovich and M.~E.~Sarabi,
Parabolic regularity in geometric variational analysis,
\emph{Trans. Amer. Math. Soc.} \textbf{374} (2021), 1711--1763.
\href{https://par.nsf.gov/servlets/purl/10478834}{NSF PAR, Theorems~5.6, 6.2 and~7.1}.
\bibitem{MMSsqp}
A.~Mohammadi, B.~S.~Mordukhovich and M.~E.~Sarabi,
Superlinear convergence of the sequential quadratic method in constrained optimization,
\emph{J. Optim. Theory Appl.} \textbf{186} (2020), 731--758.
\href{https://arxiv.org/abs/1910.06894v2}{Preprint}.
\bibitem{MSepi}
A.~Mohammadi and M.~E.~Sarabi, Twice epi-differentiability of extended-real-valued
functions with applications in composite optimization,
\emph{SIAM J. Optim.} \textbf{30} (2020), 2379--2409.
\href{https://arxiv.org/abs/1911.05236}{Preprint}.
\bibitem{MSarabiV4}
B.~S.~Mordukhovich and E.~Sarabi, Criticality of Lagrange multipliers in
variational systems, \emph{SIAM J. Optim.} \textbf{29} (2019), 1524--1557.
\href{https://doi.org/10.1137/18M1206862}{doi:10.1137/18M1206862}.
\bibitem{MTW}
B.~S.~Mordukhovich, P.~Tang and C.~Wang, Complete characterizations of
well-posedness in parametric composite optimization, preprint,
\href{https://arxiv.org/abs/2512.14124v4}{arXiv:2512.14124v4}, 2026.
\bibitem{Pataki98}
G.~Pataki, On the rank of extreme matrices in semidefinite programs
and the multiplicity of optimal eigenvalues, \emph{Math. Oper. Res.}
\textbf{23} (1998), 339--358.
\href{https://doi.org/10.1287/moor.23.2.339}{doi:10.1287/moor.23.2.339}.
\bibitem{PR98}
R.~A.~Poliquin and R.~T.~Rockafellar, Tilt stability of a local minimum,
\emph{SIAM J. Optim.} \textbf{8} (1998), 287--299.
\bibitem{SSun02}
D.~Sun and J.~Sun, Semismooth matrix-valued functions, \emph{Math. Oper. Res.}
\textbf{27} (2002), 150--169.
\bibitem{WD2024}
S.~Wang and C.~Ding, Local convergence analysis of augmented Lagrangian method
for nonlinear semidefinite programming, \emph{Comput. Optim. Appl.}
\textbf{87} (2024), 39--81. \href{https://arxiv.org/abs/2110.10594v3}{Preprint}.
\bibitem{WDZZ}
S.~Wang, C.~Ding, Y.~Zhang and X.~Zhao,
Strong variational sufficiency for nonlinear semidefinite programming and its implications,
\emph{SIAM J. Optim.} \textbf{33} (2023), 2988--3011.
\href{https://arxiv.org/abs/2210.04448}{Preprint}.
\end{thebibliography}
\end{document}